\documentclass{article}
\usepackage{amsbsy}
\usepackage{amsmath,bm,enumerate}
\usepackage{amssymb}
\usepackage{amsthm}
\usepackage{amsmath}
\usepackage{graphicx}
\usepackage{float}
\usepackage{cite}
\usepackage{subfigure}
\usepackage{color}
\usepackage{mdwlist}
\usepackage{authblk}

\allowdisplaybreaks %%%%%%长公式自动分页
\theoremstyle{definition}  \newtheorem{Def}{Definition}
\theoremstyle{definition}  \newtheorem{theorem}{Theorem}
\theoremstyle{definition}  
\theoremstyle{definition}  \newtheorem{Lemma}{Lemma}
\theoremstyle{definition}  
\theoremstyle{definition}  \newtheorem{Remark}{Remark}
\theoremstyle{definition}  \newtheorem{open problem}{Open Problem}
\theoremstyle{definition}  
\numberwithin{Def}{section}
\numberwithin{equation}{section} \numberwithin{theorem}{section}
\numberwithin{Lemma}{section} \numberwithin{Cor}{section}
\numberwithin{exmp}{section} \numberwithin{Remark}{section}
\numberwithin{open problem}{section}

\title{\Large \bf  Number and stability of periodic solutions for singular
Li\'enard equations with variable exponent operator\footnote{Research is supported by the National Natural Science Foundation of
  China (No. 12231008, 12471162, 12671192) and
the Natural Science Foundation of Henan Province (222300420449). E-mail address:
czbo@hpu.edu.cn(Z. Cheng),~hjc@ccnu.edu.cn(J.
Huang),~wangsunan0622@163.com(S. Wang).}}

\author{{ Zhibo Cheng$^{a}$, Jicai Huang$^{b}$\footnote{Corresponding author.}, Sunan Wang$^{a}$}\\
{\it\small $^{a}$ School of Mathematics and Information Science, Henan Polytechnic University, Jiaozuo 454003, P. R. China }\\
{\it\small  $^{b}$ School of Mathematics and Statistics, and Key Lab NAA--MOE,} \\
{\it\small  Central China Normal University, Wuhan 430079, P. R. China}\\
}
\date{}
\begin{document}
\maketitle
\begin{center}
\begin{minipage}{14cm}
{\bf Abstract:}
%Variable exponent $p(t)$-Laplacian operator plays an important role in functionally graded materials (FGMs) and Micro-electromechanical systems (MEMS).
The coupling of variable exponent operators with singular terms imposes great challenges to the following
singular Li\'enard equations with the variable exponent $p(t)$-Laplacian operator
$$(\phi_{p(t)}(x'))'+f(x)x'+\mu(t)x^{\delta}+\frac{b(t)}{x^\rho}=e, $$
where $\phi_{p(t)}(u) = |u|^{p(t)-2}u$ and $p\in C(\mathbb{R};
(1,+\infty))$ is $T$-periodic for some $T>0$. By constructing
new upper and lower solutions, we first establish a criterion
for the periodic Ambrosetti-Prodi problem. Further, we find some
novel asymptotic behaviors of periodic solutions with respect to the
parameter $e$, and that the equation can admit a pair of periodic
solutions, one locally asymptotically stable and the other unstable.
Finally, we apply the main results to Micro-electromechanical
systems (MEMS).

\

\end{minipage}
\end{center}

\section{\Large{Introduction}}

\par\noindent

The study of nonlinear differential operators has attracted
considerable interest within differential equations and dynamical systems.
In particular, nonlinear systems governed by the $p$-Laplacian operator have demonstrated
 significant value in both theoretical investigations and practical applications. For example, the classical
 constant exponent $p$-Laplacian operator has been extensively employed in modeling some application problems, such
 as nonlinear vibrations \cite{Mansevich, Pucci}, non-Newtonian fluid mechanics \cite{Antontsev, Mastorakis},
 image processing \cite{Kuijper, Elomataz}, and dielectric materials \cite{Clemente, Korman}, etc.
However, in many real problems, the nonlinear diffusion coefficients or the mechanical responses of the medium often vary
with time or spatial position. It naturally leads to the development of the variable exponent $p(t)$-Laplacian operator, which takes the form:
$$\phi_{p(t)}(x'):=|x'|^{p(t)-2}x',$$
where $p(t)$ denotes a positive continuous function and describes how the degree of
nonlinearity in the system evolves over time. This extension
introduces additional non-autonomous features into the model and
more accurately reflects physical reality. For instance, in
functionally graded materials (FGMs) \cite{Antontsev, Radulescu} and
Micro-electro-mechanical systems (MEMS) \cite{Esposito, Ruzicka,
Zhikov}, material parameters, ambient temperature, and electric
field intensity may vary with time or spatial location, resulting in
nonlinear responses with non-constant characteristics. In such
contexts, the variable exponent $p(t)$-Laplacian operator provides a
more realistic mathematical framework for capturing the dynamical
behaviors of these systems.

In electrostatically actuated MEMS resonators \cite{Clemente,
Ghergu, Korman, Younis}, for example, when considering functionally
graded materials or large deformation effects, the dimensionless
form of the governing dynamic model can be expressed as:
\begin{equation}{\label{eq1.1a}}
m(\phi_{p(t)}(u'))'+cu'+ku=\frac{\varepsilon_0 A V^2(t)}{2(d-u)^2},
\end{equation}
where $u$ denotes the displacement of the resonator, which has a
mass $m$. Here, $u=0$ corresponds to the undeformed spring configuration, whereas $u=d$ corresponds to contact between the two plates. $p(t)$
characterizes the time-dependent material nonlinearity (e.g., the
power-law exponent in the stress-strain relationship). The applied
periodic voltage is given by $ V(t)=v_{dc}+v_{ac}\cos(\omega t), $
here $v_{dc}$ is the DC voltage component, $v_{ac}$ denotes the
amplitude of the AC voltage, and $\omega$ the angular frequency. The
positive constants $A$, $c$, $k$, $\varepsilon_0$ stand for the area
of the capacitor plates, the viscous damping coefficient, the spring
stiffness, and the permittivity of vacuum, respectively.
Eq. \eqref{eq1.1a} has a singularity at $u=d$. By introducing the
translation transformation $x = d- u$, this singularity is shifted to
the origin, and Eq. \eqref{eq1.1a} can be reformulated as
\begin{equation}{\label{eq5.1}}
(\phi_{p(t)}(x'))'+\frac{c}{m}x'+\frac{k}{m}x+\frac{\varepsilon_0
AV^2(t)}{2m x^2}=\frac{kd}{m}.
\end{equation}
In 2013, Guti$\mathrm{\acute{e}}$rrez and Torres \cite{Gutierrez}
discussed the special case: $p(t)\equiv 2$ for $t\in\mathbb{R}$,
under which Eq. \eqref{eq5.1} becomes as
\begin{equation}{\label{eq1.2a}}
x''+\frac{c}{m}x'+\frac{k}{m}x+\frac{\varepsilon_0 AV^2(t)}{2m
x^2}=\frac{kd}{m}.
\end{equation}
They showed the existence of a threshold $d_0 \in\mathbb{R}$ such
that Eq. \eqref{eq1.2a} with $v_{dc}>v_{ac}$ (i.e., attractive
singularity) admits no, at least one or two $T$-periodic solutions
when $d<d_0, ~d=d_0$ or $d>d_0$, respectively, this pattern is known
as an {\it Ambrosetti-Prodi}~(AP)~type result \cite{AP, Mawhin, Mawhin2}. In
2025, Cheng et al. \cite{Cheng2025} further examined the dynamical
behaviors of periodic solutions to Eq. \eqref{eq1.2a} as the
parameter $d$ varies, under the condition $v_{dc}> v_{ac}$.

In this paper, we aim to explore the AP type result and asymptotic dynamics of periodic solutions for a class of
singular Li\'enard equations with the variable exponent $p(t)$-Laplacian operator
\begin{equation}{\label{eq1.1}}
   (\phi_{p(t)}(x'))'+f(x)x'+\mu(t)x^{\delta}+\frac{b(t)}{x^\rho}=e,
    \end{equation}
where $p\in C(\mathbb{R};(1,+\infty))$ is $T$-periodic for some
$T>0$, $f\in C(\mathbb{R};\mathbb{R})$, $\mu\in
C(\mathbb{R};\mathbb{R})$ and $b\in C(\mathbb{R};(0,+\infty))$
(i.e., attractive singularity) are $T$-periodic, $\delta$ and $\rho$
are two positive constants, $e\in\mathbb{{R}}$ is a parameter.
Obviously, Eq. \eqref{eq1.1a} (or \eqref{eq5.1}) arises as a special
case of Eq. \eqref{eq1.1}.

In the past decade, the AP type result for singular differential
equations has drawn considerable interest (see \cite{Cheng, Fonda,
Godoy, Kong, Yu2022, Yu2024}).  In 2017, Fonda and Sfecci
\cite{Fonda} investigated  Eq. \eqref{eq1.1} in the case that
$p(t)\equiv 2$, i.e.,
\begin{equation}{\label{eq1.3}}
   x''+f(x)x'+\mu(t)x^{\delta}+\frac{b(t)}{x^\rho}=e,
    \end{equation}
where $\min_{t\in[0,T]} \mu>0$ (i.e., coercivity
condition) is $T$-periodic, and $\delta\in(0,1)$ (sublinear case).
They obtained the AP type result for Eq. \eqref{eq1.3}. In 2024,
 Yu et al. \cite{Yu2024} extended the results of \cite{Fonda} to the case where $\mu\in C(\mathbb{R}; \mathbb{R})$ is sign-changing and $T$-periodic, that
is, $\mu(t)$ does not satisfy the coercivity condition. Moreover, they
investigated the asymptotic behaviors of periodic solutions of Eq.
\eqref{eq1.3} with respect to the parameter $e$. In 2026, Jebelean et al.~\cite{Jebelean}  studied a special case of \eqref{eq1.1} in which $\mu(t)\equiv 0$ and $b(t)\equiv b>0$. Using the method of lower and upper solutions, they established the existence of a positive $T$-periodic solution.

Equation~\eqref{eq1.1}, which we study here, involves the variable-exponent $p(t)$-Laplacian and has a nonlinear term whose structure differs from that considered by Jebelean et al.~\cite{Jebelean}. Specifically, the singular term in their equation is autonomous and depends only on the unknown $x$. In equation~(1.4), both the power term and the singular term are nonautonomous, and the coefficient of the power term is allowed to change sign. Thus, in addition to the interaction between the variable-exponent operator and the nonlinearity, we must address the difficulties arising from the time dependence of both coefficients and the possible sign changes of the coefficient of the power term. We further investigate how the multiplicity of periodic solutions varies with the parameter and establish an Ambrosetti-Prodi type result. We also characterize the two distinct asymptotic behaviors of periodic solutions as $e\to+\infty$ and analyze the stability of the two corresponding families of periodic solutions.

It is worth noting that the coupling of variable exponent operators
with singular terms imposes great challenges to the study of periodic
solutions. On one hand, since the exponent $p(t)$ varies with the
time variable $t$, the nonlinear growth of the operator becomes
non-uniform and exhibits pronounced periodic oscillations. As a
consequence, periodic solutions of Eq. \eqref{eq1.1} fail to admit
{\it a priori} estimates under a unified scale, rendering the
classical analytical techniques developed for the constant exponent
$p$ case inapplicable \cite{Bereanu1, Cheng, Feltrin, Mansevich}. On
the other hand, although the method of upper and lower solutions has
been widely employed in the study of related problems \cite{Fonda,
Godoy, Yu2022, Yu2024}, the corresponding theorems available in the
literature are primarily established for constant exponent $p$ or
linear cases. In the variable-exponent $p(t)$-Laplacian equation studied here, both the power nonlinearity $\mu(t)x^\delta$ and the singular term $b(t)x^{-\rho}$ depend explicitly on time, and the coefficient $\mu(t)$ may change sign. These features make it more difficult to construct lower and upper solutions and to establish multiplicity. To address these difficulties, we use the structure of eq. \eqref{eq1.1} to construct suitable lower and upper solutions. We then combine truncation and continuation arguments to prove a strict lower and upper solutions theorem and derive the corresponding Leray-Schauder degree formula. These results provide the basis for establishing an AP type multiplicity result.
Moreover, we find some novel asymptotic behaviors and stability of periodic
solutions with respect to the parameter $e$, more precisely, as
$e\to+\infty$, Eq. \eqref{eq1.1} admits exactly two distinct classes
of periodic solutions: the first class converges uniformly to zero
at a rate of $e^{-\frac{1}{\rho}}$,  whereas the second diverges
uniformly to $+\infty$ at a rate proportional
$e^{\frac{1}{\delta}}$. Under suitable conditions, the small solution is unstable and the large solution is locally asymptotically stable for all sufficiently large $e$. Our methods provide a crucial analytical framework for exploring AP type result and asymptotic dynamics of periodic solutions.

The paper is structured as follows. In Section 2, applying
continuation Theorem \cite{Garcia}, we prove that lower and upper
solutions theorem of Eq. \eqref{eq1.1} (see Theorem \ref{the2.1}).
In Section 3, we provide {\it a priori} estimates of Eq.
\eqref{eq1.1}, that is, lower bounds, upper bounds and estimates of
the first derivative. In Section 4, by combining the upper and lower
solutions theorem with the Leray-Schauder
degree, we derive an AP type result for Eq. \eqref{eq1.1} (see
Theorems \ref{the4.1} and \ref{the4.2}). Further, we find a novel
dynamical behavior of periodic solutions w.r.t. the parameter $e$ (see
Theorem \ref{the4.1}).  Moreover, under additional conditions, we show that for all sufficiently large $e$, the small periodic solution is unstable and the large periodic solution is locally asymptotically stable. We prove instability by direct perturbation estimates. For stability, we analyze the Floquet multipliers and use the Lyapunov function constructed in Appendix~B to treat the degenerate constant solution. Besides, the range of $\delta$ is extended to $(0,
+\infty)$, which means that $\mu(t)x^\delta$ may satisfy sublinear
($\delta\in(0,p_*-1$)), semilinear ($\delta=p_*-1$), or superlinear
($\delta\in(p_*-1,+\infty)$) cases, here
$p_*:=\min\limits_{t\in[0,T]}p(t)$.
 In Section 5, we apply the main results to Micro-electromechanical systems (MEMS) \eqref{eq5.1} with the variable exponent
$p(t)$-Laplacian operator.

~~~~~~~~~~~~~~~~~~~~~~~~~~~~~~~~~~~~~~~~~~~~~~~~~~~~~~~~~~~~~~~~~~~~~~~~~~~~~~~~~~~~~~~~~~~~~~~~~~~~~~~~~~~~~~~~~~~~~~~~~~~~~~~~~~~~

\section{Lower and upper solutions theorem}

\par\noindent

First we introduce some notation. Let  $$C_{T}:=\{x\in
C(\mathbb{R}):~x(t+T)=x(t)~\mbox{for~all}~t\in\mathbb{R}\}$$ and
$$C^1_{T}:=\{x\in
C^1(\mathbb{R}):~x(t+T)=x(t)~\mbox{for~all}~t\in\mathbb{R}\}$$
 be
Banach spaces with the respective norm
$\|x\|_\infty:=\max\limits_{t\in\mathbb{R}}|x(t)|$ and
$\|x\|:=\max\{\|x\|_\infty,\|x'\|_\infty\}.$ For given $\mu\in C_T$,
we define
$$\overline{\mu}:=\frac{1}{T}\int^{T}_{0}\mu(t)dt,~~\mu_+(t):=\frac{|\mu(t)|+\mu(t)}{2},
~~\mu_-(t):=\frac{|\mu(t)|-\mu(t)}{2}.$$

First, we consider the $T$-periodic problem
\begin{equation}{\label{eq2.1aa}}
 (\phi_{p(t)}(x'))'=\tilde{f}(t,x,x'),
 \end{equation}
where $\tilde{f}:[0,T]\times\mathbb{R}\times\mathbb{R}\rightarrow\mathbb{R}$
is a Carath\'eodory function.

\begin{Lemma}{\label{lem2.1a}} (Continuation theorem \cite[Theorem 4.1]{Garcia}) Let $\Omega \subset C^1_T$ be a bounded open set. If\\
(i) For every $\lambda\in(0,1]$, the equation
$$(\phi_{p(t)}(x'))'=\lambda
\tilde{f}(t,x,x'), ~~~~x(0)=x(T),~~x'(0)=x'(T)$$ admits no solutions on $\partial\Omega$.\\
(ii) The equation $$
\tilde{F}(a):=\frac{1}{T}\int^T_0\tilde{f}(t,a,0)dt=0$$ admits no periodic solution on $\partial\Omega\cap\mathbb{R}$.\\
(iii) The Brouwer degree of $\tilde{F}$
$$\deg_{B}\{\tilde{F},\Omega\cap\mathbb{R},0\}\neq0.$$
 Then Eq. \eqref{eq2.1aa} admits at least one $T$-periodic solution in $\bar{\Omega}$.
 \end{Lemma}

In what follows, we present a definition of lower (and upper)
solutions specifically tailored to Eq. \eqref{eq1.1}, extending the
classical framework in \cite{Coster}.

\begin{Def}{\label{Def2.1}} A strict lower solution $\alpha: [0,T]\to (0,+\infty)$ of eq. \eqref{eq1.1} is a $C^1$-function satisfying
$\phi_{p(\cdot)}(\alpha'(\cdot))\in C^1$, $\alpha(0)=\alpha(T)$ with
$\alpha'(0)\geq\alpha'(T)$, and
$$(\phi_{p(t)}(\alpha'))'+f(\alpha)\alpha'
+\mu(t)\alpha^\delta+\frac{b(t)}{\alpha^\rho}> e,~~~t\in[0,T],$$
Similarly, a strict upper solution $\beta: [0,T]\to (0,+\infty)$
satisfies $\phi_{p(\cdot)}(\beta'(\cdot))\in C^1$,
$\beta(0)=\beta(T)$ with $\beta'(0)\leq\beta'(T)$, and
$$(\phi_{p(t)}(\beta'))'+f(\beta)\beta'
+\mu(t)\beta^\delta+\frac{b(t)}{\beta^\rho}< e,~~~t\in[0,T].$$
\end{Def}

From \cite{Bereanu1, Rach},
let $P,~Q:{C_{T}}\rightarrow{C_{T}}$ be continuous projectors and
$H:C([0,T])\rightarrow C^1([0,T])$ a continuous linear operator, defined by
$$Px(t):=x(0),~~~Q x(t):=\frac{1}{T}\int^{T}_{0}x(\nu)d\nu,~~~Hx(t):=\int^{t}_{0}x(\nu)d\nu.$$
Put
\begin{equation}{\label{eq2.2aabb}}
\mathcal{F}_{e}(x):=Px-Q\mathcal{N}_{e}(x)+H\circ\mathcal{M}^{-1}\circ(I-Q_{\phi})\circ[H(I-Q)\mathcal{N}_{e}](x),
\end{equation}
where
$\mathcal{N}_{e}(x):=-f(x)x'-\mu(t)x^\delta-\frac{b(t)}{x^{\rho}}+e$~
for~$t\in[0,T]$, and $Q_{\phi}:C([0,T])\rightarrow\mathbb{{R}}$ is
a continuous function, which satisfies
$$\int^{T}_{0}\mathcal{M}^{-1}(h(t)-Q_{\phi}(h))dt=0,~
~~~\text{where}~\mathcal{M}^{-1}[z]:=\phi_{p(t)}^{-1}(z).$$ It
follows from \cite{Bereanu1} that $\mathcal{F}_{e}$ is a
completely continuous operator on each bounded subset of $C_T^1$ whose elements have a common positive lower bound. Moreover, $x$ is a positive $T$-periodic
solution of Eq. \eqref{eq1.1} exactly when it is a fixed point of
$\mathcal{F}_{e}$.

Applying Lemma \ref{lem2.1a}, we establish the
result below.

\begin{theorem}{\label{the2.1}}
If Eq. \eqref{eq1.1} has a strict lower solution $\alpha$ and a strict
upper solution $\beta$ satisfying $\alpha(t)< \beta(t)$ for all
$t\in[0,T]$, then there exists a solution $x$ with $\alpha(t)<x(t)<
\beta(t)$ for all $t\in[0,T]$. Moreover, there exists $M>0$ such
that
$\deg_{LS}(I-\mathcal{F}_{e},\Omega_{\alpha,\beta},0)=1$, where
$$\Omega_{\alpha,\beta}:=\{x\in C^1_T:~\alpha(t)<x(t)<\beta(t),~~|x'(t)|<M,~\text{for}~t\in[0,T]\}.$$
\end{theorem}

\begin{proof}
We define a function $\psi\in
C(\mathbb{R}\times\mathbb{R};(0,+\infty))$,  which is $T$-periodic
in $t$, by
\begin{align*}
\psi(t,x):=
\begin{cases}
&\beta(t),~~~~~~~~~~\text{if}~~x> \beta(t),  \\
&x,~~~~~~~~~~~~~~\text{if}~~\alpha(t)\leq x\leq \beta(t),\\
&\alpha(t),~~~~~~~~~~\text{if}~~x<\alpha(t).\\
\end{cases}
\end{align*}
Moreover, we  define a function
$\hat{f}:\mathbb{R}\times\mathbb{R}^2\to \mathbb{R}$, which is
$T$-periodic in $t$, by
$$\hat{f}(t,x,y)=e-f(\psi(t,x))y-\mu(t)\psi^\delta(t,x)-\frac{b(t)}{\psi^\rho(t,x)}
+\kappa(x-\psi(t,x)).$$
Consider the equation
\begin{equation}{\label{eq2.3}}
(\phi_{p(t)}(x'))'=\hat{f}(t,x,x').
\end{equation}
To apply Lemma \ref{lem2.1a}, we consider the
 homotopy problem associated with Eq. \eqref{eq2.3}, for
 $\lambda\in(0,1]$,
\begin{equation}{\label{eq2.4}}
(\phi_{p(t)}(x'))'=\lambda\hat{f}(t,x,x').
\end{equation}

In what follows, let $x\in C^1_T$ be a positive periodic solution of
Eq. \eqref{eq2.4} for some $\lambda\in(0,1]$. We take
$0<M_1<\alpha_*$ and $M_2>\beta^*$, here
$\alpha_*:=\min\limits_{t\in[0,T]}\alpha(t)$ and
$\beta^*:=\max\limits_{t\in[0,T]}\beta(t)$, choosing $\kappa>0$ sufficiently large, such that
\begin{equation}{\label{eq2.5}}
e-\mu(t)\beta^\delta(t)-\frac{b(t)}{\beta^\rho(t)}+\kappa(M_2-\beta(t))>0~~\mbox{and}~~
e-\mu(t)\alpha^\delta(t)-\frac{b(t)}{\alpha^\rho(t)}+\kappa(M_1-\alpha(t))<0,
\end{equation}
and we show that $M_1<x(t)<M_2,$ for $t\in\mathbb{R}$. If not, let
$t_*,~t^*\in[0,T]$ satisfy $x(t_*):=\min\limits_{t\in[0,T]}x(t)\leq
M_1$, $x(t^*):=\max\limits_{t\in[0,T]}x(t)\geq M_2$, and
$x'(t_*)=x'(t^*)=0$. Since $x$  is a positive periodic solution of
Eq. \eqref{eq2.4}, we obtain from the first inequality of
\eqref{eq2.5} that
\begin{eqnarray}
(\phi_{p(t)}(x'(t)))'\big|_{t=t^*}&=&\lambda(e-\mu(t^*)\beta^\delta(t^*)
-\frac{b(t^*)}{\beta^\rho(t^*)}+\kappa(x(t^*)-\beta(t^*)))\nonumber\\
&\geq&\lambda(e-\mu(t^*)\beta^\delta(t^*)
-\frac{b(t^*)}{\beta^\rho(t^*)}+\kappa(M_2-\beta(t^*)))>0. \label{eq2.6}
\end{eqnarray}
This implies that there exists $\varepsilon_1>0$  with
$\phi_{p(t)}(x')$ is strictly increasing on
$(t^*,t^*+\varepsilon_1)$. Since
$$\phi_{p(t)}(x'(t))>\phi_{p(t^*)}(x'(t^*))=0,~~\mbox{for}~t\in(t^*,t^*+\varepsilon_1),$$
which yields that $x'(t)>0$ for $t\in(t^*,t^*+\varepsilon_1)$. This
contradicts the choice of $t^*$. Similarly, the
latter inequality in \eqref{eq2.5} implies that
\begin{eqnarray*}
(\phi_{p(t)}(x'(t)))'\big|_{t=t_*}&=&\lambda(e-\mu(t_*)\alpha^\delta(t_*)
-\frac{b(t_*)}{\alpha^\rho(t_*)}+\kappa(x(t_*)-\alpha(t_*)))\nonumber\\
&\leq&\lambda(e-\mu(t_*)\alpha^\delta(t_*)
-\frac{b(t_*)}{\alpha^\rho(t_*)}+\kappa(M_1-\alpha(t_*)))<0.
\end{eqnarray*}
This implies that there exists $\varepsilon_2>0$ for which $x$ is strictly
decreasing on $(t_*,t_*+\varepsilon_2)$, which conflicts with the definition of $t_*$.

Next, we show that there exists $M_3>0$ for which
$$\|x'\|_\infty<M_3.$$
Multiplying Eq.
\eqref{eq2.4} by $x$ and integrating from $0$ to $T$ leads to
\begin{equation*}
\begin{split}
\int^T_0(\phi_{p(t)}(x'(t)))'x(t)dt+\lambda\int^T_0f(\psi(t,x(t)))x(t)x'(t)dt
&+\lambda\int^T_0 \mu(t)\psi^{\delta}(t,x(t))x(t)dt+
\lambda\int^T_0\frac{b(t)x(t)}{\psi^{\rho}(t,x(t))}dt\\
&+\lambda \kappa \int^T_0(\psi(t,x(t))-x(t))x(t)dt=\lambda\int^T_0 e x(t)dt.
\end{split}
\end{equation*}
Since
$\int^T_0(\phi_{p(t)}(x'(t)))'x(t)dt=-\int^T_0|x'(t)|^{p(t)}dt$, it
follows from $M_1<x(t)<M_2$ for $t\in\mathbb{R}$ and the above
equality that
\begin{equation}{\label{eq2.8}}
\int^T_0|x'(t)|^{p(t)}dt\leq
\|f\|_{M}M_2\int^T_0|x'(t)|dt+\|\mu\|_\infty
TM_2^{\delta+1}+\frac{\bar{b}T M_2}{M_1^\rho}+2\kappa TM^2_2+|e|M_2 T,
\end{equation}
where $\|f\|_M:=\max\limits_{M_1<\gamma<M_2}|f(\gamma)|$.
 Further, applying H\"older inequality, we obtain from \eqref{eq2.8} that
\begin{eqnarray*}
\int^T_0|x'(t)|^{p_*}dt&=&\int_{|x'(t)|\leq1}|x'(t)|^{p_*}dt+\int_{|x'(t)|>1}|x'(t)|^{p_*}dt\nonumber\\
&\leq& T+\int^T_0|x'(t)|^{p(t)}dt\nonumber\\
&\leq&
\|f\|_{M}M_2T^{\frac{1}{q}}\left(\int^T_0|x'(t)|^{p_*}dt\right)^{\frac{1}{p_*}}+\|\mu\|_\infty
TM_2^{\delta+1}+\frac{\bar{b}T M_2}{M_1^\rho}+2\kappa TM^2_2+|e|M_2 T+T
\end{eqnarray*}
where
$q:=\frac{p_*}{p_*-1}.$ Because $p_*>1$, there exists $M^*>0$ giving
\begin{equation}{\label{eq2.9}}
\int^T_0|x'(t)|^{p_*}dt\leq M^*.
\end{equation}
As $x(0)=x(T)$, there is a point $t_0\in[0,T]$ with $x'(t_0)=0$.
Applying H\"older inequality, one derives from Eq. \eqref{eq2.4}
together with \eqref{eq2.9} and $\|x'\|_\infty>1$ that
{\small\begin{eqnarray*}
\|x'\|_\infty^{p_*-1}&\leq& \max_{t\in[0,T]}|\phi_{p(t)}(x')|\nonumber\\
              &\leq&\max_{t\in[0,T]}\left|\int^t_{t_0}(\phi_{p(s)}(x'(s)))'ds\right|\nonumber\\
              &\leq&\int^T_0|f(\psi(t,x(t)))||x'(t)|dt+\int^T_0|\mu(t)||\psi^\delta(t,x(t))|dt
              +\int^T_0\frac{|b(t)|}{|\psi^\rho(t,x(t))|}dt+\kappa\int^T_0|\psi(t,x(t))-x(t)|dt+|e|T\nonumber\\
              &\leq&\|f\|_MT^{\frac{1}{q}}(M^*)^{\frac{1}{p_*}}+\|\mu\|_\infty T
              M_2^\delta+\frac{\|b\|_\infty T}{M_1^\rho}+2\kappa M_2T+|e|T:=M_3^*.
              \end{eqnarray*}}
This yields
\begin{equation}{\label{eq2.11}}
\|x'\|_\infty\leq \max\{1, (M_3^*)^{\frac{1}{p_*-1}} \}<1+\max\{1, (M_3^*)^{\frac{1}{p_*-1}} \}:=M_3.
\end{equation}

Let
$$ \Omega_{M_1, M_2}:=\{ x\in
C^1_T:~M_1<x(t)<M_2,~~|x'(t)|<M_3,~\mbox{for}~t\in\mathbb{R}\}.$$
Evidently, condition (i) of Lemma \ref{lem2.1a} holds. Besides, one
has from \eqref{eq2.5} that
$$ \tilde{F}(M_1)=\frac{1}{T}\int^T_0\hat{f}(t,
M_1,0)dt<0~~\mbox{and}~~\tilde{F}(M_2)=\frac{1}{T}\int^T_0\hat{f}(t,
M_2,0)dt>0,$$ hence, condition (ii) of Lemma \ref{lem2.1a} follows. Further, $\deg_{B}(\tilde{F},\Omega_{M_1, M_2}\cap
\mathbb{R}, 0)=1$, we get that (iii) of Lemma \ref{lem2.1a}
holds. Therefore, based on Lemma \ref{lem2.1a}, Eq. \eqref{eq2.3}
admits at least one positive solution in $\overline{\Omega}_{M_1,
M_2}$.

Further, we prove that if $x$ is a positive periodic solution of Eq.
\eqref{eq2.3}, then $\alpha(t)<x(t)<\beta(t)$ for $t\in\mathbb{R}$.
If not, assume that $t_1\in[0,T]$ satisfies
$$ \max_{t\in[0,T]}(\alpha(t)-x(t))=\alpha(t_1)-x(t_1)\geq0.$$
In the first case if $t_1\in(0,T)$, then $\alpha'(t_1)=x'(t_1)$ and
one can find a sequence $\{t_k\} \subset (t_1,T)$ with $t_k \to t_1$
satisfying $\alpha'(t_k)-x'(t_k)\leq0$. Since
$\phi_{p(t)}:\mathbb{R}\to \mathbb{R}$ is strictly increasing
on $[0,T]$, we give
$$
\phi_{p(t_k)}(\alpha'(t_k))-\phi_{p(t_1)}(\alpha'(t_1))\leq\phi_{p(t_k)}(x'(t_k))-\phi_{p(t_1)}(x'(t_1)),$$
which implies
\begin{equation}{\label{eq2.12}}
 (\phi_{p(t)}(\alpha'(t)))'|_{t=t_1}\leq
(\phi_{p(t)}(x'(t)))'|_{t=t_1}. \end{equation}
 Thus, since
$\alpha'(t_1)=x'(t_1)$ and $\alpha$ is a strict lower solution of
Eq. \eqref{eq1.1},  we get
\begin{equation*}
\begin{split}
(\phi_{p(t)}(\alpha'(t)))'|_{t=t_1}\leq&
(\phi_{p(t)}(x'(t)))'|_{t=t_1}=\hat{f}(t_1,x(t_1), x'(t_1))\\
=&
e-f(\alpha(t_1))x'(t_1)-\mu(t_1)\alpha^{\delta}(t_1)-\frac{b(t)}{\alpha
^\rho(t_1)}+\kappa(x(t_1)-\alpha(t_1))\\
\leq&
e-f(\alpha(t_1))\alpha'(t_1)-\mu(t_1)\alpha^{\delta}(t_1)-\frac{b(t)}{\alpha
^\rho(t_1)}\\
<& (\phi_{p(t)}(\alpha'(t)))'|_{t=t_1},
\end{split}
\end{equation*}
which is a contradiction. In the second case, if
$$\max_{t\in[0,T]}(\alpha(t)-x(t))=\alpha(0)-x(0)=\alpha(T)-x(T)\geq0,$$
then $\alpha'(0)\leq x'(0)$ and $\alpha'(T) \geq x'(T)$. Because
$\alpha$ is a strict lower solution of Eq. \eqref{eq1.1}, we get
that $\alpha'(0)\geq\alpha'(T)$ from Definition \ref{Def2.1}. Thus
one has that $\alpha'(0)-x'(0)=\alpha'(T)-x'(T)=0$. Therefore,
$\phi_{p(0)}(\alpha'(0))=\phi_{p(0)}(x'(0))$. Conversely, we
obtain from \eqref{eq2.12} that
\begin{equation*}
 (\phi_{p(t)}(\alpha'(t)))'|_{t=0}\leq
(\phi_{p(t)}(x'(t)))'|_{t=0}. \end{equation*} Similar to the proof
of the first case, a similar argument leads to a
contradiction. Hence, $\alpha(t)<x(t)$ on $[0,T]$.
By the same reasoning, since $\beta$ is a strict upper solution of Eq.
\eqref{eq1.1}, $x(t)<\beta(t)$ throughout $[0,T]$.

Finally, we compute the Leray-Schauder degree. Define
$$\hat{\mathcal N}_e(x)(t):=\hat f(t,x(t),x'(t)).$$
For $\lambda\in[0,1]$, consider the compact homotopy
$$\mathcal H(\lambda,x):=Px-Q\hat{\mathcal N}_e(x)
+H\circ\mathcal M^{-1}\circ(I-Q_\phi)\left[\lambda H(I-Q)\hat{\mathcal N}_e(x)\right].$$
Suppose that
\begin{equation}{\label{eq2.11aa}}
x=\mathcal H(\lambda,x).
\end{equation}
Evaluating \eqref{eq2.11aa} at
$t=0$, we obtain $Q\hat{\mathcal N}_e(x)=0$. If $\lambda\in(0,1]$,
Differentiating \eqref{eq2.11aa} with respect to $t$, we get
$$x'(t)=\mathcal M^{-1}
\left[\lambda H(I-Q)\hat{\mathcal N}_e(x)-Q_\phi\left(\lambda H(I-Q)\hat{\mathcal N}_e(x)\right)
\right](t).$$
Using the definition of $\mathcal M^{-1}$, we have
$$\phi_{p(t)}(x'(t))=
\lambda H(I-Q)\hat{\mathcal N}_e(x)(t)
-Q_\phi\left(\lambda H(I-Q)\hat{\mathcal N}_e(x)\right).$$
Differentiating the above equation with respect to $t$ yields
$$\left(\phi_{p(t)}(x')\right)'
=\lambda(I-Q)\hat{\mathcal N}_e(x)=\lambda\hat{\mathcal N}_e(x)
=\lambda\hat f(t,x,x').$$
Thus $x$ is a $T$-periodic solution of Eq. \eqref{eq2.4}. By the preceding
estimates, $M_1<x(t)<M_2$ for all $t\in[0,T]$ and
$\|x'\|_\infty<M_3$. Consequently, $\mathcal H(\lambda,\cdot)$ has no
fixed points on $\partial\Omega_{M_1,M_2}$ for $\lambda\in(0,1]$.

When $\lambda=0$, we have
$$\mathcal H(0,x)=Px-Q\hat{\mathcal N}_e(x).$$
Every fixed point of $\mathcal H(0,\cdot)$ is a constant function
$x(t)\equiv a$, where $a$ satisfies
$$\tilde F(a):=\frac{1}{T}\int_0^T\hat f(t,a,0)\,dt=0.$$
It follows from \eqref{eq2.5} that
$\tilde F(M_1)<0<\tilde F(M_2)$. Hence there are no fixed
points on $\partial\Omega_{M_1,M_2}$ when $\lambda=0$. By the
finite-dimensional reduction property of the Leray-Schauder degree,
$$\deg_{LS}\left(I-\mathcal H(0,\cdot),
\Omega_{M_1,M_2},0\right)=\deg_B\left(\tilde F,(M_1,M_2),0\right)=1.$$
The homotopy invariance of the degree now gives
$$\deg_{LS}\left(I-\mathcal H(1,\cdot),\Omega_{M_1,M_2},0\right)=1.$$
The preceding strict lower and upper solution arguments show that the solution of  Eq. \eqref{eq2.3} in $\Omega_{M_1,M_2}$ satisfies
$\alpha(t)<x(t)<\beta(t)$ for all $t\in[0,T]$. Therefore, by the
excision property,
$$\deg_{LS}(I-\mathcal F_{e},\Omega_{\alpha,\beta},0)=\deg_{LS}\left(I-\mathcal H(1,\cdot),
\Omega_{\alpha,\beta},0\right)=\deg_{LS}\left(I-\mathcal H(1,\cdot),
\Omega_{M_1,M_2},0\right)=1.$$
\end{proof}

\begin{Remark}
Jebelean et al.~\cite{Jebelean} used ordered lower and upper solutions $\alpha\leq\beta$ to establish the existence of positive periodic solutions for a variable-exponent $p(t)$-Laplacian equation with an attractive singular term $g(x)$. In contrast, in eq. \eqref{eq1.1}, the coefficients of both the power term $\mu(t)x^\delta$ and the singular term $b(t)x^{-\rho}$ depend on time, and $\mu(t)$ is allowed to change sign. These features make it more difficult to construct lower and upper solutions and to derive the associated estimates. Specifically, when the coefficient of the power term changes sign, the nonlinearity need no longer have a fixed sign, while the time dependence of the coefficient of the singular term makes that term more difficult to control. Thus, constructing lower and upper solutions that satisfy strict differential inequalities requires taking into account both the time dependence of the two terms and their interaction. In this setting, Theorem~2.1 establishes a strict lower and upper solutions theorem for the variable-exponent equation with a nonautonomous power term and a singular term. It proves the existence of a periodic solution between the strict lower and upper solutions and further establishes the corresponding Leray--Schauder degree formula, showing that the degree is $1$. These results further enrich the theory of lower and upper solutions for variable-exponent $p(t)$-Laplacian equations.
\end{Remark}

~~~~~~~~~~~~~~~~~~~~~~~~~~~~~~~~~~~~~~~~~~~~~~~~~~~~~~~~~~~
~~~~~~~~~~~~~~~~~~~~~~~~~~~~
~~~~~~~~~~~~~~~
\section{A priori estimates}

\par\noindent  A priori bounds for
positive $T$-periodic solutions of Eq. \eqref{eq1.1} are derived in this section, that is, lower
bounds, upper bounds and estimates for the first derivative.

\begin{Lemma}{\label{lem3.1}}
\textit{Assume that $\overline{\mu}>0$. Then $e>0$ is necessary
for Eq. \eqref{eq1.1} to admit a positive $T$-periodic
solution.}
\end{Lemma}
\begin{proof}
Consider an arbitrary positive $T$-periodic solution $x(t)$ of Eq.
\eqref{eq1.1}. Dividing Eq. \eqref{eq1.1} by
$x^\delta$ and integrating from $0$ to $T$ yields
$$\int^T_0\frac{(\phi_{p(t)}(x'(t)))'}{x^\delta(t)}dt+\int^T_0\frac{f(x(t))x'(t)}{x^{\delta}(t)}dt+\bar{\mu}T
+\int^T_0\frac{b(t)}{x^{\rho+\delta}(t)}dt=\int^T_0\frac{e}{x^\delta(t)}dt.
$$
Since
$\int^T_0\frac{(\phi_{p(t)}(x'(t)))'}{x^\delta(t)}dt
=\delta\int^T_0\frac{|x'(t)|^{p(t)}}{x^{1+\delta}(t)}dt\geq0$
and $\int^T_0\frac{f(x(t))x'(t)}{x^{\delta}(t)}dt=0$, the above
equality implies
\begin{equation}{\label{eq3.1a}}
\bar{\mu}T+\int^T_0\frac{b(t)}{x^{\rho+\delta}(t)}dt\leq\int^T_0\frac{e}{x^\delta(t)}dt.
\end{equation}
Because $b(t)>0$ on $[0,T]$, we give
$$ \bar{\mu}T\leq\int^T_0\frac{e}{x^\delta(t)}dt,$$
which implies $e>0$.
\end{proof}

\subsection{Lower bounds}

We define from Lemma \ref{lem3.1} that $\mathfrak{N}\subseteq
C^{1}_{T}\times (0,+\infty)$
  denote the set containing $(x,e)$, where $x$ is a
positive $T$-periodic solution of Eq. \eqref{eq1.1} related to $e$.

\begin{Lemma}{\label{lem3.2}}
\textit{Assume that $\overline{\mu}>0$. Then there exists a
 constant $\mathcal{K}>0$ such that
\begin{align*}
x(t;e)>\left(\frac{b_*}{2e+\mathcal{K}}\right)^{\frac{1}{\rho}},
~~~~\text{for}~t\in[0,T],~(x,e)\in\mathfrak{N},
\end{align*}
where $b_*=\min\limits_{t\in[0,T]}b(t)$.}
\end{Lemma}

\begin{proof}
Suppose $(x,e)\in \mathfrak{N}$, then
\begin{equation}{\label{eq3.2a}}
(\phi_{p(t)}(x'(t;e)))'+ f(x(t;e))x'(t;e)+ \mu(t)x^\delta(t;e)+\frac{
b(t)}{x^\rho(t;e)}= e.
\end{equation}
Choose $\tilde{t}\in[0,T]$ satisfying
$x(\tilde{t};e)=\min\limits_{t\in[0,T]}x(t;e)$. Then $x'(\tilde{t};e)=0$, and we
claim that
\begin{equation}{\label{eq3.3a}}
(\phi_{p(t)}(x'(t;e)))'|_{t=\tilde{t}}\geq 0.
\end{equation}
If not, suppose that
$(\phi_{p(t)}(x'(t;e)))'<0$ on $(\tilde{t},\tilde{t}+\eta)$ for some $\eta\in[0,T]$. Hence,
$\phi_{p(t)}(x'(t;e))$ decreases strictly on $(\tilde{t},\tilde{t}+\eta)$.
Thus
$$
\phi_{p(t)}(x'(t;e))<\phi_{p(\tilde{t})}(x'(\tilde{t};e))=0,
~~~~\mbox{for}~t\in(\tilde{t},\tilde{t}+\eta).$$
By the
definition of $\phi_{p(t)}(x)$, $x'(t;e)<0$ on $(\tilde{t},\tilde{t}+\eta)$, which violates the minimality of
$\tilde{t}$. Combining \eqref{eq3.2a} and \eqref{eq3.3a}, we obtain
\begin{eqnarray}
0\leq
(\phi_{p(t)}(x'(t;e)))'|_{t=\tilde{t}}&=&e-\mu(\tilde{t})x^\delta(\tilde{t};e)-\frac{b(\tilde{t})}{x^\rho(\tilde{t};e)}\nonumber\\
&\leq&e-\frac{b_*}{x^\rho(\tilde{t};e)}+\|\mu\|_\infty x^\delta(\tilde{t};e).
\label{eq3.4a}
\end{eqnarray}
If
$x(\tilde{t};e)<\left(\frac{b_*}{2\|\mu\|_\infty+1}\right)^{\frac{1}{\delta+\rho}},$
we give
\begin{equation}{\label{eq3.5a}}
\|\mu \|_\infty x^\delta(\tilde{t};e)<\frac{b_*}{2x^\rho(\tilde{t};e)}.
\end{equation}
Giving \eqref{eq3.5a} to \eqref{eq3.4a},
$$0<e+\frac{b_*}{2x^\rho(\tilde{t};e)}-\frac{b_*}{x^\rho(\tilde{t};e)}
=e-\frac{b_*}{2x^\rho(\tilde{t};e)}.$$
This implies
\begin{equation}{\label{eq3.6a}}
x(\tilde{t};e)>\left(\frac{b_*}{2e}\right)^{\frac{1}{\rho}}.
\end{equation}
Combining \eqref{eq3.4a} with \eqref{eq3.6a},
$$
x(\tilde{t} ;e)\geq\min\left\{\left(\frac{b_*}{2e}\right)^{\frac{1}{\rho}},
~\left(\frac{b_*}{2\|\mu\|_\infty+1}\right)^{\frac{1}{\delta+\rho}}\right\}.
$$
Furthermore, by choosing $\mathcal{K}$ sufficiently large, one has
$$\left(\frac{b_*}{2e+\mathcal{K}}\right)^{\frac{1}{\rho}}<\min\left\{\left(\frac{b_*}{2e}\right)^{\frac{1}{\rho}},
~\left(\frac{b_*}{2\|\mu\|_\infty+1}\right)^{\frac{1}{\delta+\rho}}\right\}.$$
Hence, we get

~~~~~~~~~~~~~~~~~~~~~~~~~~~~~~~~~~~~~~~
 $
x(t;e)>\left(\frac{b_*}{2e+\mathcal{K}}\right)^{\frac{1}{\rho}},$ for
$t\in[0,T]$, $(x,e)\in\mathfrak{N}.$
\end{proof}

\subsection{Upper bounds}

For convenience, we use $x_n$ to denote a positive $T$-periodic
solution of Eq. \eqref{eq1.1} when $e=e_n$. Further, we denote
$$ M_n:=\max\{x_n(t): t\in[0, T]\},~~~~ m_n:=\min\{x_n(t):t\in[0,T]\}.$$
\begin{Lemma}{\label{lem3.3a}}(\cite[Lemma 3.1]{Yu2022})
\textit{Let $x_n\in C^1_T.$ Then for every $p>1$, we give
$$
M_n-m_n\leq\frac{T^{\frac{p-1}{p}}}{2}\left(\int^T_0|x'_n(t)|^pdt\right)^{\frac{1}{p}}.$$}
\end{Lemma}

\begin{Lemma}{\label{lem3.3}}
\textit{Assume that $\bar{\mu}>0$ and $\delta\in(0,p_*-1)$.
Let $\{(x_n,e_n)\}^{+\infty}_{n=1}\subseteq\mathfrak{N}$ be
a sequence satisfying
\begin{equation}{\label{eq3.7a}}
\lim_{n\to +\infty}M_n=+\infty. \end{equation} Then
\begin{equation}{\label{eq3.8a}}
\lim_{n\to+\infty}\frac{m_n}{M_n}=1. \end{equation} }
\end{Lemma}

\begin{proof}
Consider a sequence $\{(x_n,e_n)\}^{+\infty}_{n=1}\subseteq\mathfrak{N}$, then
\begin{equation}{\label{eq3.9a}}
(\phi_{p(t)}(x_n'(t)))'+f(x_n(t))x_n'(t)
+\mu(t)x_n^{\delta}(t)+\frac{b(t)}{x_n^\rho(t)}=e_n,
\end{equation}
for $n\in\mathbb{N}$. Multiplying Eq. \eqref{eq3.9a}
by $x_n^\rho$ and integrating over $[0,T]$ results in
$$
\int^T_0(\phi_{p(t)}(x_n'(t)))'x_n^\rho(t)dt+\int^T_0f(x_n(t))x_n^\rho(t)x_n'(t)dt
+\int^T_0\mu(t)x_n^{\delta+\rho}(t)dt+\bar{b}T=\int^T_0 e_nx_n^{\rho}(t)dt.
$$
Since
$\int^T_0(\phi_{p(t)}(x_n'(t)))'x_n^\rho(t)dt=-\rho\int^T_0x_n^{\rho-1}(t)|x_n'(t)|^{p(t)}dt$
and $\int^T_0f(x_n(t))x_n^\rho(t)x_n'(t)dt=0$, the above equality
leads to
\begin{equation}{\label{eq3.10a}}
\rho\int^T_0x_n^{\rho-1}(t)|x_n'(t)|^{p(t)}dt=\int^T_0 \mu(t)x_n^{\delta+\rho}(t)dt+\bar{b}T-\int^T_0e_nx_n^{\rho}(t)dt.
\end{equation}

Set
$$z_n(t):=\left(\max\{1,x_n(t)\}\right)^{\frac{p_*+\rho-1}{p_*}}.$$
Then $z_n$ is an absolutely continuous $T$-periodic function, and
$$z_n'(t)=
\begin{cases}
0, & x_n(t)\leq 1,\\
\frac{p_*+\rho-1}{p_*} x_n^{\frac{\rho-1}{p_*}}(t)x_n'(t),& x_n(t)>1,
\end{cases}
$$
for almost every $t\in[0,T]$. Further, it follows from \eqref{eq3.10a} that
\begin{eqnarray}
\frac{\rho p_{*}^{p_*}}{(p_*+\rho-1)^{p_*}}
\int^T_0|z_n'(t)|^{p_*}dt&=&\rho\int_{\{x_n(t)>1,~|x_n'(t)|\leq1\}}x_n^{\rho-1}(t)|x_n'(t)|^{p_*}dt
+\rho\int_{\{x_n(t)>1,~|x_n'(t)|>1\}}x_n^{\rho-1}(t)|x_n'(t)|^{p_*}dt\nonumber\\
&\leq&\rho T\max\{1,M_n^{\rho-1}\}+\rho\int_0^T x_n^{\rho-1}(t)|x_n'(t)|^{p(t)}dt\nonumber\\
&\leq&\rho T\max\{1,M_n^{\rho-1}\}
+\int_0^T\mu(t)x_n^{\delta+\rho}(t)dt+\bar{b}T\\
&\leq& \rho T\max\{1,M_n^{\rho-1}\}+\bar \mu^+M_n^{\delta+\rho}T+\bar{b}T.
\label{eq3.12a}
\end{eqnarray}
It follows from Lemma \ref{lem3.3a} and \eqref{eq3.12a} that
\begin{align}
\left(\left(\max\{1,M_n\}\right)^{\frac{p_*+\rho-1}{p_*}}
-\left(\max\{1,m_n\}\right)^{\frac{p_*+\rho-1}{p_*}}
\right)^{p_*}
&\leq \frac{T^{p_*-1}}{2^{p_*}}
\int_0^T|z_n'(t)|^{p_*}\,dt
\nonumber\\
&\leq \frac{(\frac{p_*+\rho-1}{p_*})^{p_*}T^{p_*}}{2^{p_*}}
\left[\max\{1,M_n^{\rho-1}\}
+\frac{\bar{\mu^+}}{\rho}M_n^{\delta+\rho}
+\frac{\bar b}{\rho}
\right].
\label{eq3.13a}
\end{align}
Since $M_n\to+\infty$, we have $M_n>1$ for all sufficiently large
$n$. Dividing \eqref{eq3.13a} by
$M_n^{p_*+\rho-1}$ gives
$$\begin{aligned}\left(
1-\left(\frac{\max\{1,m_n\}}{M_n}\right)^{\frac{p_*+\rho-1}{p_*}}
\right)^{p_*}\leq\frac{(\frac{p_*+\rho-1}{p_*})^{p_*}T^{p_*}}{2^{p_*}}
\left(\frac{\max\{1,M_n^{\rho-1}\}} {M_n^{p_*+\rho-1}}
+\frac{\overline{\mu^+}}{\rho M_n^{p_*-1-\delta}}
+\frac{\bar b}{\rho M_n^{p_*+\rho-1}}\right).
\end{aligned}$$
One has from \eqref{eq3.7a} and $\delta\in(0,p_*-1)$ that
$\frac{\max\{1,m_n\}}{M_n}\longrightarrow 1$.
Finally, $$0\leq\frac{\max\{1,m_n\}-m_n}{M_n}\leq\frac1{M_n}\longrightarrow0.$$
Hence, \eqref{eq3.8a} is true.
\end{proof}

\begin{Lemma}{\label{lem3.4}}
\textit{Assume that $\overline{\mu}>0$ and $\delta\in(0, p_*-1)$.
Then there exists a positive integer $\mathcal{V}$ such that
\begin{align}{\label{eq3.14a}}
x(t;e)<\mathcal{V}(1+e)^{\frac{1}{\delta}},
~~~~\text{for}~t\in[0,T],~(x,e)\in\mathfrak{N}.
\end{align}}
\end{Lemma}

\begin{proof}
Suppose that \eqref{eq3.14a} does not hold. One can select a sequence
$\{(x_{n},e_{n})\}_{n=1}^{+\infty}\subseteq\mathfrak{N}$
 satisfying
$$ M_{n}>n(1+e_n)^{\frac{1}{\delta}},~~\text{for}~n\in\mathbb{N}.$$
The above inequality yields
$$\left(\frac{1}{n}\right)^\delta>\frac{1}{M_n^\delta}+\frac{e_n}{M_n^\delta}>0,~~\text{for}~n\in\mathbb{N}.$$
This implies that $\lim\limits_{n\to +\infty}M_n=+\infty$ and
$\lim\limits_{n\to +\infty}\frac{e_n}{M_n^{\delta}}=0$.

It follows from  $\mu\in C([0,T];\mathbb{R})$ and $\overline{\mu}>0$
that
$$0\leq\frac{\overline{\mu_{-}}}{\overline{\mu_+}}<1.$$
Define
\begin{align}{\label{eq3.15a}}
\theta:=\frac{1}{2}\left(1-\left(\frac{\overline{\mu_{-}}}{\overline{\mu_{+}}}\right)^{\frac{1}{\delta}}\right).
\end{align}
Note that $\theta\in(0,\frac{1}{2}]$. Hence, one has from Lemma
\ref{lem3.3} that there exists $n_0\in\mathbb{N}$ for which
\begin{align}{\label{eq3.16a}}
m_n \geq(1-\theta) M_n, \quad \text { for } n> n_0.
\end{align}
 Integrating Eq. \eqref{eq3.9a} from $0$ to $T$, it
follows from \eqref{eq3.16a} and $b(t)>0$ on $[0,T]$ that
$$
\begin{aligned}
  T e_n &=\int_0^T \mu(t)x_n^\delta(t)dt+\int_0^T \frac{b(t)}{x_n^\rho(t)}dt  \\
& \geq \int_0^T \mu_{+}(t)x_n^\delta(t) d t-\int_0^T \mu_{-}(t)x_n^\delta(t) d t \\
& \geq T\left(\overline{\mu_{+}} m_n^\delta-\overline{\mu_{-}}M_n^\delta\right) \\
& \geq T\left(\overline{\mu_{+}}(1-\theta)^\delta
M_n^\delta-\overline{\mu_{-}} M_n^\delta\right), \quad \text { for }
n> n_0.
\end{aligned}
$$

Dividing the above inequality by $TM_n^\delta$, we obtain
$$\frac{e_n}{M_n^\delta}\geq\overline{\mu^+}(1-\theta)^\delta-\overline{\mu^-}.$$
By \eqref{eq3.15a}, $1-2\theta
=\left(\frac{\overline{\mu^-}}{\overline{\mu^+}}\right)^{1/\delta}$. Since
$\theta>0$ and $\delta>0$, it follows that
$$0\geq\overline{\mu^+}(1-\theta)^\delta-\overline{\mu^-}>
\overline{\mu^+}(1-2\theta)^\delta-\overline{\mu^-}=0,$$
which is a contradiction. This implies that \eqref{eq3.14a} is
satisfied.
\end{proof}

\begin{Lemma}{\label{lem3.5}}
\textit{Assume that $\mu(t)\geq0$ for $t\in[0,T]$ and $\bar\mu>0$. Set
$$\sigma:=\max\left\{\frac1\delta,\frac1{p_*-1}\right\}.$$ Then there
exists a positive integer $\mathcal{V}^*$ such that
\begin{align*}
x(t;e)<\mathcal{V}^*(1+e)^{\sigma},~~
~~\text{for}~t\in[0,T],~(x,e)\in\mathfrak{N}.
\end{align*}}
\end{Lemma}

\begin{proof} From \eqref{eq3.1a} and \eqref{eq3.2a}, one has
$$\bar{\mu}T\leq\int^T_0\frac{e}{x^\delta(t;e)}dt.$$
By the mean value of integral, one find $t_2\in[0,T]$ with
\begin{equation}{\label{eq3.17a}}
x(t_2;e)\leq\left(\frac{e}{\bar{\mu}}\right)^{\frac{1}{\delta}}.
\end{equation}
By \eqref{eq3.17a} and H\"older inequality,we derive that
\begin{eqnarray}
  x(t;e)&=&\frac{1}{2}(x(t;e)+x(t-T;e))\nonumber\\
        &=&\frac{1}{2}\left(x(t_2;e)+\int^t_{t_2}x'(\nu;e)d\nu+x(t_2;e)
        -\int^{t_2}_{t-T}x'(\nu;e)d\nu\right)\nonumber\\
        &\leq& x(t_2;e)+\frac{1}{2}
        \left(\int^t_{t_2}|x'(\nu;e)|d\nu+\int^{t_2}_{t-T}|x'(\nu;e)|d\nu\right)\nonumber\\
        &\leq&\left(\frac{e}{\bar{\mu}}\right)^{\frac{1}{\delta}}+\frac{1}{2}\int^T_0|x'(t;e)|dt\nonumber\\
  &\leq&\left(\frac{e}{\bar{\mu}}\right)^{\frac{1}{\delta}}+\frac{T^{\frac{1}{q}}}{2}
  \left(\int^T_0|x'(t;e)|^{p_*}dt\right)^{\frac{1}{p_*}},
{\label{eq3.18a}}
\end{eqnarray}
where $q=\frac{p_*}{p_*-1}$.

Integrating \eqref{eq3.2a} over $[0,T]$ yields
\begin{equation}{\label{eq3.19a}}
\int^T_0 \mu(t)x^\delta(t;e)dt+\int^T_0\frac{b(t)}{x^\rho(t;e)}dt=eT.
\end{equation}
Besides, multiplying  \eqref{eq3.2a} by $x$ and
integrating over $[0,T]$ gives
\begin{eqnarray*}
\int^T_0|x'(t;e)|^{p(t)}dt&=&\int^T_0\mu(t)x^{\delta+1}(t;e)dt
+\int^T_0\frac{b(t)}{x^{\rho-1}(t;e)}dt-e\int^T_0x(t;e)dt\\
&\leq&\|x\|_\infty\left(\int^T_0\mu(t)x^\delta(t;e)dt
+\int^T_0\frac{b(t)}{x^\rho(t;e)}dt\right),
\end{eqnarray*}
as $e>0$. Giving \eqref{eq3.18a} and \eqref{eq3.19a} to the above
inequality,
\begin{equation}{\label{eq3.20a}}
\int^T_0|x'(t;e)|^{p(t)}dt\leq
eT\left(\left(\frac{e}{\bar{\mu}}\right)^{\frac{1}{\delta}}+\frac{T^{\frac{1}{q}}}{2}
  \left(\int^T_0|x'(t;e)|^{p_*}dt\right)^{\frac{1}{p_*}}\right).
\end{equation}
Further, we give from \eqref{eq3.20a} that
\begin{align*}
\int^T_0|x'(t;e)|^{p_*}dt=&\int_{|x'(t;e)|>1}|x'(t;e)|^{p_*}dt+\int_{|x'(t;e)|\leq1}|x'(t;e)|^{p_*}dt\\
\leq& \int^T_0|x'(t;e)|^{p(t)}dt+T \\
\leq&T\bar\mu^{-\frac{1}{\delta}}e^{1+\frac{1}{\delta}}
+\frac{T^{1+\frac{1}{q}}}2e \left(\int^T_0|x'(t;e)|^{p_*}dt\right)^{\frac{1}{p_*}}+T.
  \end{align*}
Define
$$
B_e:=\frac{\int^T_0|x'(t;e)|^{p_*}dt}{(1+e)^{p_*\sigma}}.
$$
Since
$$1+\frac1\delta\leq p_*\sigma,~~1-(p_*-1)\sigma\leq0,$$
dividing the preceding inequality by
$(1+e)^{p_*\sigma}$ yields
$$
B_e\leq T\bar\mu^{-1/\delta}
+\frac{T^{1+1/q}}2B_e^{1/p_*}+T.
$$
Since $p_*>1$, one can find a constant $M_4^*>0$
satisfying
\begin{equation}{\label{eq3.21a}}
B_e\leq M_4^*.
\end{equation}
Consequently,
$$\int_0^T|x'(t;e)|^{p_*}\,dt\leq M_4^*(1+e)^{p_*\sigma}.$$
Combining \eqref{eq3.18a} and \eqref{eq3.21a}, and recalling that
$\sigma\geq1/\delta$, we obtain
$$
\begin{aligned}
x(t;e)
&\leq \bar\mu^{-1/\delta}e^{1/\delta}
+\frac{T^{1/q}}2(M_4^*)^{1/p_*}(1+e)^\sigma\\
&\leq
\left(
\bar\mu^{-1/\delta}
+\frac{T^{1/q}}2(M_4^*)^{1/p_*}
\right)(1+e)^\sigma\\
&<\mathcal V^*(1+e)^\sigma,
\end{aligned}
$$
where $\mathcal V^*>\left(
\bar\mu^{-1/\delta}
+\frac{T^{1/q}}2(M_4^*)^{1/p_*}
\right)$ is a positive integer. This completes the proof.
\end{proof}

\begin{Remark}{\label{rem3.1}}
Assume that $\bar{\mu}>0$ and $0<\delta<p_*-1$.
By Lemmas \ref{lem3.2} and \ref{lem3.4}, there exist positive constants
$K$ and $\mathcal V$, with $\mathcal V^\rho>b_*/K$,
such that
\begin{equation}{\label{eq3.23a}}
\left(
\frac{b_*}{2e+\mathcal{K}}\right)^{\frac{1}{\rho}}<x(t;e)<\mathcal{V}(1+e)^{\frac{1}{\delta}},
~~~~\mbox{for}~t\in[0,T],~(x,e)\in\mathfrak{N}.
\end{equation}
If $\mu(t)\geq0$ for all $t\in[0,T]$,
$\bar{\mu}>0$, and $\delta>0$, then Lemmas \ref{lem3.2}
and \ref{lem3.5} yield positive constants $K$ and
$\mathcal V^*$, with $\mathcal (V^{*})^{\rho}>\frac{b_*}{\mathcal{K}}$,
such that
$$\left(\frac{b_*}{2e+K}\right)^{1/\rho}
<x(t;e)<\mathcal V^*(1+e)^\sigma,~~t\in[0,T],~~(x,e)\in\mathcal N,$$
where $\sigma=\max\left\{\frac{1}{\delta},\frac{1}{p_*-1}\right\}$.
\end{Remark}

\subsection{An estimate of the first derivative}

\begin{Lemma}{\label{lem3.6}}
\textit{Assume that $\overline{\mu}>0$ and $\delta\in(0, p_*-1)$.
Then there exists a positive function $\gamma(e)$  such that
\begin{align*}
|x'(t;e)|<\gamma(e), ~~~~\text{for}~t\in[0,T],~(x,e)\in\mathfrak{N}.
\end{align*}}
\end{Lemma}

\begin{proof}By the $T$-periodicity of $x(\cdot;e)$, one can find $t_3\in[0,T]$ with $x'(t_3;e)=0$. Integrating \eqref{eq3.2a} over $[t_3,t]$ yields
$$\phi_{p(t)}(x'(t;e))+\int^t_{t_3}f(x(\nu;e))x'(\nu;e)d\nu+
\int^t_{t_3}\left(\mu(\nu)x^\delta(\nu;e)+\frac{b(\nu)}{x^\rho(\nu;e)}\right)d\nu
=e\int^t_{t_3}d\nu
$$
because $\phi_{p(t_3)}(x'(t_3;e))=0$. Let $F$ be a primitive
 of $f$. From \eqref{eq3.23a} and the above
equality, one has {\small \begin{eqnarray}
|x'(t;e)|^{p(t)-1}&=&\left|e(t-t_3)-F(x(t;e))+F(x(t_3;e))-
\int^t_{t_3}\left(\mu(\nu)x^\delta(\nu;e)+\frac{b(\nu)}{x^\rho(\nu;e)}\right)d\nu\right|\nonumber\\
&\leq&
eT+2\max\limits_{(\frac{b_*}{2e+\mathcal{K}})^{\frac{1}{\rho}}<x<\mathcal{V}(1+e)^{\frac{1}{\delta}}}|F(x)|+\|\mu\|_\infty
T\mathcal{V}^\delta(1+e)+\frac{T\bar{b}(2e+\mathcal{K})}{b_*}:=\gamma^\dag(e),
\label{eq3.25a}
\end{eqnarray}}
for $t\in[0,T]$. If $|x'(t;e)|>1$, choose $t_e\in[0,T]$ such that $|x'(t_e;e)|=\|x'(\cdot;e)\|_\infty$. We can conclude from \eqref{eq3.25a} that
$$ \|x'(\cdot;e)\|_\infty^{p_*-1}\leq |x'(t_e;e)|^{p(t_e)-1}\leq \gamma^\dag(e),~~~~\mbox{for}~t\in[0,T],$$
Hence
$$\|x'(t,e)\|_\infty\leq
\max\{1,(\gamma^\dag(e))^{\frac{1}{p_*-1}}\}<1
+\max\{1,(\gamma^\dag(e))^{\frac{1}{p_*-1}}\}
:=\gamma(e),~~~~\mbox{for}~t\in[0,T],~(x,e)\in\mathfrak{N}.$$
This completes the proof.
\end{proof}

Using the bounds in Lemmas \ref{lem3.2} and  \ref{lem3.5} and arguing as in the proof of Lemma \ref{lem3.6}, we obtain the following result.

\begin{Lemma}{\label{lem3.7}}
\textit{Assume that $\mu(t)\geq0$ for $t\in[0,T]$ and $\bar{\mu}>0$.
Then there exists a positive function $\gamma^*(e)$  such that
\begin{align*}
|x'(t;e)|<\gamma^*(e),
~~~~\text{for}~t\in[0,T],~(x,e)\in\mathfrak{N}.
\end{align*}}
\end{Lemma}

~~~~~~~~~~~~~~~~~~~~~~~~~~~~~~~~~~~~~~~~~~~~~~~~~~~~~~~~~~~~~~~~~~~~~~~~~~~~~~~~~~~~~~~~~~~~~~~~~~~~~~

\section{AP type result and asymptotic dynamics}
In this section, applying the method of lower and upper solutions
(i.e. Theorem \ref{the2.1}) and Leray-Schauder degree theory, we
prove the bifurcation and asymptotic dynamics of positive
$T$-periodic solution to Eq. \eqref{eq1.1}. First, we give the
related theorems. Define
$$H_\xi:=\max\limits_{t\in[0,T]}\left\{\mu(t)\xi^\delta+\frac{b(t)}{\xi^\rho}\right\},
~~~\xi>0.$$

\begin{theorem}{\label{the4.1}}
\textit{Assume that $\overline{\mu}>0$ and $\delta\in(0,p_*-1)$.
Then there exists a positive constant $e_0\in(0, H_\xi]$ such
that}

\textit{$(i)$ for $e<e_{0}$,~Eq. \eqref{eq1.1} admits no positive
$T$-periodic solution;}

\textit{$(ii)$ for $e=e_{0}$,~Eq. \eqref{eq1.1} admits at least one
positive $T$-periodic solution;}

\textit{$(iii)$ for $e>e_{0}$,~Eq. \eqref{eq1.1} admits at least two
positive $T$-periodic solutions $x_{1}(t;e)$ and $x_{2}(t;e)$. \\
As the parameter $e$ varies, the two solution families exhibit the following
dynamical behavior:
\begin{align}{\label{eq4.1}}
\lim_{e\to +\infty} x_1(t;e)=0,~~\mbox{and}~~\lim_{e\to
+\infty}x_2(t;e)=+\infty, \quad \text{for}~t\in[0,T];
\end{align}
\begin{align}{\label{eq4.2}}
\left(\frac{b_*}{2}\right)^{\frac{1}{\rho}}\leq\liminf_{e\to
+\infty} x_1(t;e)\cdot e^{\frac{1}{\rho}}\leq\limsup_{e\to +\infty}
x_1(t;e) \cdot e^{\frac{1}{\rho}}\leq
\|b\|_\infty^\frac{1}{\rho}, \quad \text{for}~t\in[0,T];
\end{align}
\begin{align}{\label{eq4.3}}
\lim\limits_{e\rightarrow+\infty}
x_2(t;e) \cdot e^{-\frac{1}{\delta}}=
\left(\frac{1}{\overline{\mu}}\right)^{\frac{1}{\delta}}, \quad
\text{for}~t\in[0,T].
\end{align}}
\end{theorem}

\begin{theorem}{\label{the4.1aa}}

Assume the hypotheses of Theorem~\ref{the4.1}. Suppose also that
$\min_{[0,T]}\mu>0$ and that $f\in C^1((0,\infty))$ satisfies
$f(x)\ge m>0$ for all $x>0$. For all sufficiently large $e$, the small
periodic solution $x_1(\cdot;e)$ is unstable. The large periodic solution
$x_2(\cdot;e)$ is locally asymptotically stable for all sufficiently large
$e$ if either
\begin{enumerate}
\item[\textup{(i)}] $0<\delta<1$, or
\item[\textup{(ii)}] $\delta=1$ and $T\leq \frac{2m}{\bar\mu}$.
\end{enumerate}
\end{theorem}

\begin{Remark}{\label{rem4.1}}
Theorem \ref{the4.1} further characterizes an intriguing dynamical
feature of the positive $T$-periodic solutions to Eq. \eqref{eq1.1}
as the parameter $e$ varies. Specifically, we demonstrate that
Eq. \eqref{eq1.1} admits two distinct families of periodic
solutions as $e\to+\infty$. One family converges uniformly to zero at a rate of $e^{-\frac{1}{\rho}}$, while the other diverges uniformly to $+\infty$ at a rate proportional to $e^{\frac{1}{\delta}}$. Moreover, under the additional assumptions of Theorem \ref{the4.1aa}, the solution $x_1(\cdot;e)$ is unstable and $x_2(\cdot;e)$ is locally asymptotically stable for all sufficiently large $e$.
For $1<\delta<p_*-1$, however, the asymptotic estimate \eqref{eq4.1} yields
$$\int_0^T \left(
\delta\mu(t)x_2(t;e)^{\delta-1}-\frac{\rho b(t)}{x_2(t;e)^{\rho+1}}
\right)\,dt \longrightarrow +\infty
~~ \text{as } e\to+\infty.$$
Thus, for all sufficiently large $e$, this integral fails to satisfy the condition in Theorem~\ref{the4.4}(ii), so this criterion does not determine the stability of the large periodic solution.
\end{Remark}

Besides, Theorem \ref{the4.1} requires  $\delta\in(0,p_*-1)$, i.e.,
sublinear case. We next establish an analogue of Theorem
\ref{the4.1} that holds without imposing any restriction on $\delta>0$.

\begin{theorem}{\label{the4.2}}
\textit{Assume that $\mu(t)\geq0$ for $t\in[0,T]$ and $\bar{\mu}>0$.
Then there exists a positive constant $e_0^*\in(0, H_\xi]$ such
that}

\textit{$(i)$  for $e<e_{0}^*$,~Eq. \eqref{eq1.1} admits no positive $T$-periodic
solution ;}

\textit{$(ii)$  for $e=e_{0}^*$,~Eq. \eqref{eq1.1} admits at least one positive
$T$-periodic solution ;}

\textit{$(iii)$ for $e>e_{0}^*$,~Eq. \eqref{eq1.1} admits at least two positive
$T$-periodic solutions $x_{1}(t;e)$ and $x_{2}(t;e)$.}
\end{theorem}

\begin{Remark}{\label{rem4.2a}}
It is worth noting that analyzing the dynamical behavior of periodic
solutions of Eq. \eqref{eq1.1} is essential for studying
$\lim\limits_{n\to+\infty}\frac{m_n}{M_n}=1$ (see Lemma
\ref{lem3.3}), where $\delta\in(0,p_*-1)$ plays a key role in
obtaining $\lim\limits_{n\to+\infty}\frac{m_n}{M_n}=1$. However,
since Theorem \ref{the4.2} does not employ condition
$\delta\in(0,p_*-1)$, it does not adequately describe the dynamical properties of the periodic solutions of Eq. \eqref{eq1.1}.
\end{Remark}

\begin{Remark}{\label{rem4.3}}
Comparing Theorems \ref{the4.1} with \ref{the4.2}, one can find that
Theorem \ref{the4.1} allow $\mu(t)$ to change sign with
$\bar{\mu}>0$, which is incompatible with the coercivity condition. Theorem
\ref{the4.2} requires that $\mu(t)$ is nonnegative on $[0,T]$, allowing $\mu$ to vanish at some points. Hence, the function $\mu(t)$ in Theorem
\ref{the4.1} may be relatively weak. On the other hand, Theorem
\ref{the4.1} requires the exponent $\delta\in(0,p_*-1)$, that is, the
sublinear case. In Theorem \ref{the4.2}, the range of $\delta$ is
extended to $(0, +\infty)$, which means that $\mu(t)x^\delta$ may
satisfy sublinear ($\delta\in(0,p_*-1)$), semilinear
($\delta=p_*-1$), or superlinear ($\delta\in(p_*-1,+\infty)$) cases.
 Obviously, the exponent $\delta$ in
Theorem \ref{the4.2} can be more general.
\end{Remark}

\subsection{The Ambrosetti-Prodi type result}

\par\noindent
In this subsection, we prove the AP type result of
Theorem \ref{the4.1} in the following three steps.

\begin{proof} {\bf Step 1.} \textit{ We claim that there exists $e_0\ge 0$
such that the Eq. \eqref{eq1.1} admits at least one
$T$-periodic solution for $e>e_0$, whereas no such solution exists for $e<e_0$. }

First, we fix a constant $\xi\in\left(\left(\frac{b_*}{\mathcal{K}}\right)^{\frac{1}{\rho}},
\mathcal{V}\right)$, where $\mathcal{K}$ and $\mathcal{V}$ are  defined in
Remark \ref{rem3.1}. Since $K$ and $\mathcal V$ may be enlarged, this interval can contain any prescribed $\xi>0$. Put $\beta(\cdot;e)\equiv \xi$, it is clear
that $\beta'(\cdot;e)=0$ and
\begin{equation*}
\begin{split}
&(\phi_{p(t)}(\beta'(\cdot;e)))'+f(\beta(\cdot;e))\beta'(\cdot;e)
+\mu(t)\beta^\delta(\cdot;e)+
\frac{b(t)}{\beta^\rho(\cdot;e)}\\
=&\mu(t)\beta^\delta(\cdot;e)+\frac{b(t)}{\beta^\rho(\cdot;e)}\\
\leq&H_\xi,~~~~\mbox{for}~t\in[0,T],
\end{split}
\end{equation*}
where $H_\xi$ is given in Theorem \ref{the4.1}. Hence,
Definition \ref{Def2.1} ensures that $\beta(\cdot;e)\equiv \xi$ constitutes a strict upper solution of Eq. \eqref{eq1.1} whenever $e>H_\xi$. On the other
hand, define
$\alpha(\cdot;e)\equiv\left(\frac{b_*}{2e+\mathcal{K}}\right)^{\frac{1}{\rho}}$,
it is obvious that $\alpha'(\cdot;e)=0$. Then, we give
\begin{align*}
&(\phi_{p(t)}(\alpha'(\cdot;e)))'+f(\alpha(\cdot;e))\alpha'(\cdot;e)
+\mu(t)\alpha^\delta(\cdot;e)
+\frac{b(t)}{\alpha^\rho(\cdot;e)} \\
=&\,\mu(t)\alpha^\delta(\cdot;e)+\frac{b(t)}{\alpha^\rho(\cdot;e)} \\
=&\,\mu(t)\Bigl(\frac{b_*}{2e+\mathcal{K}}\Bigr)^{\delta/\rho}
+\frac{b(t)}{b_*}(2e+\mathcal{K}) \\
\geq&\,2e+\mathcal{K}-\|\mu\|_\infty\Bigl(\frac{b_*}{\mathcal{K}}\Bigr)^{\delta/\rho} \\
>&\,e,~~~~\mbox{for}~t\in[0,T],
\end{align*}
where the last inequality holds for $\mathcal{K}>0$ large enough. Hence, $\alpha(\cdot;e)$ constitutes a strict lower solution of Eq.
\eqref{eq1.1} associated with $e$.  Let
$$ \Omega_1=\left\{x\in
C^1_T:~\left(\frac{b_*}{2e+\mathcal{K}}\right)^{\frac{1}{\rho}}
<x(t;e)<\xi,~|x'(t;e)|<\gamma(e),~\mbox{for}~t\in[0,T]\right\},$$
where $\gamma(e)$ is defined in Lemma \ref{lem3.6}. Then, using
Theorem \ref{the2.1},
$deg_{LS}(I-\mathcal{F}_e,\Omega_1,0)$ is well-defined and takes the value
$1$ for $e>H_\xi$, ensuring the existence of at least
one positive $T$-periodic solution of Eq. \eqref{eq1.1}.

Next, we claim the existence of $e_0$, that is, we prove that
if Eq. \eqref{eq1.1} has a positive $T$-periodic solution
$x(\cdot;e)$ for $e=e_1$, then Eq. \eqref{eq1.1} admits a positive
$T$-periodic solution for all $e>e_1$.

In fact, let $e_1>0$ be a parameter, and $x(\cdot;e_1)$ denote a
positive $T$-periodic solution of Eq. \eqref{eq1.1} when $e=e_1$.
Besides, fix an arbitrary $e>e_1$. Then,
$$
(\phi_{p(t)}(x'(t;e_1)))'+f(x(t;e_1))x'(t;e_1)
+\mu(t)x^\delta(t;e_1)+\frac{b(t)}{x^\rho(t;e_1)}=e_1<e.$$
This yields that $\beta(\cdot;e)\equiv x(\cdot;e_1)$ serves as a strict
upper solution of Eq. \eqref{eq1.1} for the parameter $e$. Thus, the
same argument directly proves the conclusion.

{\bf Step 2.} \textit{ We claim that Eq. \eqref{eq1.1} admits a positive
$T$-periodic solutions at $e=e_0$ and that $e_0>0$.}

Let $e_n=e_0+\frac{1}{n}$. By Step 1, for every $n\in\mathbb{N}$,
Eq.~\eqref{eq1.1} admits a positive $T$-periodic solution $x_n$
corresponding to $e=e_n$. Set $E=e_0+1$. Since $0<e_n\le E$,
Remark \ref{rem3.1} and the estimate in the proof of Lemma \ref{lem3.6} yield

$$\left(\frac{b_*}{2E+\mathcal K}\right)^{\frac{1}{\rho}}\leq x_n(t)\leq \mathcal V (1+E)^{\frac{1}{\delta}},~~|x_n'(t)|\leq \gamma(E),~~t\in[0,T],~~n\in\mathbb{N}.$$
Define
$$y_n(t):=\phi_{p(t)}(x_n'(t)).$$
The continuity of $p$, together with the uniform bound on $x_n'$,
implies that $\{y_n\}$ is uniformly bounded on $[0,T]$.
Moreover, Eq.~\eqref{eq1.1} gives
$$y_n'(t)=e_n-f(x_n(t))x_n'(t)-\mu(t)x_n^\delta(t)-\frac{b(t)}{x_n^\rho(t)}.$$
Consequently,
$$\|y_n'\|_\infty
\leq E+\gamma(E)\max_{s\in[\left(\frac{b_*}{2E+\mathcal K}\right)^{\frac{1}{\rho}},\mathcal V (1+E)^{\frac{1}{\delta}}]}|f(s)|+\|\mu\|_\infty (\mathcal V (1+E)^{\frac{1}{\delta}})^\delta+\frac{\|b\|_\infty}{\frac{b_*}{2E+\mathcal K}}.$$
Thus, both $\{x_n\}$ and $\{y_n\}$ are uniformly bounded and
equicontinuous on $[0,T]$. By the Arzel\'a-Ascoli theorem,
after passing to a subsequence, there exist
$x,y\in C([0,T])$ such that
$$x_n\to x,\qquad y_n\to y~~\text{uniformly on }[0,T].$$

Consider the inverse map
\begin{equation*}
\Psi(t,s):=\phi_{p(t)}^{-1}(s)=
\begin{cases}
\operatorname{sgn}(s)|s|^{1/(p(t)-1)}, & s\ne0,\\
0, & s=0.
\end{cases}
\end{equation*}
Since $p$ is continuous and $\min_{t\in[0,T]}p(t)>1$,
the map $\Psi$ is continuous on $[0,T]\times\mathbb{R}$,
and hence uniformly continuous on every compact subset.
Therefore,
$$x_n'(t)=\Psi(t,y_n(t))\to \Psi(t,y(t))~~\text{uniformly on }[0,T].$$
Passing to the limit in
$$x_n(t)=x_n(0)+\int_0^t x_n'(s)\,ds,$$
we obtain $x\in C^1([0,T])$ and
$x'(t)=\Psi(t,y(t))$.
In particular,
$$x_n\to x\quad\text{in }C^1([0,T]),~~y(t)=\phi_{p(t)}(x'(t)).$$
Using this convergence and the uniform positive lower bound,
we may pass to the limit in the integral identity for $y_n$,
obtaining
$$y(t)=y(0)+\int_0^t\left[e_0-f(x(s))x'(s)
-\mu(s)x^\delta(s)-\frac{b(s)}{x^\rho(s)}\right]\,ds.$$
Hence $y\in C^1([0,T])$, and $x$ satisfies Eq.~\eqref{eq1.1}
with $e=e_0$. Furthermore,
$$x(t)\geq a>0,~~x(0)=x(T),\qquad x'(0)=x'(T),$$
where the periodic boundary conditions follow from the
$C^1$-convergence. Thus, $x$ is a positive $T$-periodic solution
at $e=e_0$. Lemma \ref{lem3.1} then implies $e_0>0$.
Together with Step 1, this gives $e_0\in(0,H_\xi]$.

{\bf Step 3.} \textit{ Let $e_0\ge 0$ be the same as in
step 1, we claim that Eq. \eqref{eq1.1} admits at least two positive $T$-periodic
solutions for $e>e_0$.}

Let $e_0$ denote a constant, and let $e_2>e_0$ be fixed arbitrarily. From the arguments in Step 1, Eq.
\eqref{eq1.1} possesses a positive $T$-periodic solution
$x_1\in\Omega_2$ corresponding to $e_2$,  where $\Omega_2$ is defined by
\begin{equation*}\label{def-O1}
\Omega_2:=\left\{x\in
C^1_T:\left(\frac{b_*}{2e_2+\mathcal{K}}\right)^\frac{1}{\rho}<x(t;e_2)
<\beta(t;e_2),~~|x'(t;e_2)|<\gamma(e_2),
\quad\textrm{for~}t\in[0,T]\right\},
\end{equation*}
and $deg_{LS}(I-\mathcal{F}_{e_2},\Omega_2,0)=1$. Here,
$\beta(\cdot;e_2)$ is a strict upper solution of Eq. \eqref{eq1.1}
for $e=e_2$. Let
\begin{equation*}
\Omega_3:=\left\{x\in
C^1_T:\left(\frac{b_*}{2e_2+\mathcal{K}}\right)^\frac{1}{\rho}
<x(t;e_2)<\mathcal{V}(1+e_2)^{\frac{1}{\delta}},~
~|x'(t;e_2)|<\gamma(e_2),\quad\textrm{for~}t\in[0,T]\right\}.
\end{equation*}
It is obvious that $\Omega_2\subseteq \Omega_3$. One has from Remark
\ref{rem3.1} and Lemma \ref{lem3.6} that the Leray-Schauder degrees
$\deg_{LS}(I-\mathcal{F}_{e},\Omega_3,0)$ is well-defined for all
$e\in[0,e_2]$.

 Using Lemma \ref{lem3.1}, when $e=0$, Eq. \eqref{eq1.1} possesses no positive $T$-periodic solution. This yields that
  $\deg_{LS}(I-\mathcal{F}_0,\Omega_3,0)=0$. Together with the homotopy invariance property of
   Leray-Schauder degree, we give
\begin{equation*}
\deg_{LS}(I-\mathcal{F}_{e_2},\Omega_3,0)=\deg_{LS}(I-\mathcal{F}_0,\Omega_3,0)=0.
\end{equation*}
Let $\Omega_4:=\Omega_3\backslash\overline{\Omega_2}$. Then either
there is a fixed point of $\mathcal{F}_{e_2}$ in $\partial\Omega_4$
or $\mathcal{F}_{e_2}(x)\not=x$ for $x\in\partial\Omega_4$. If
$\mathcal{F}_{e_2}(x)\not=x$ holds, then the additivity property of
Leray-Schauder degree results in
\begin{equation*}
\deg_{LS}(I-\mathcal{F}_{e_2},\Omega_4,0)=
\deg_{LS}(I-\mathcal{F}_{e_2},\Omega_3,0)-\deg_{LS}(I-\mathcal{F}_{e_2},\Omega_2,0)=-1.
\end{equation*}
Hence, there exists another positive $T$-periodic solution
$x_2\in \overline{\Omega_4}$. Consequently, since
$e_2\in(e_0,+\infty)$ was arbitrary, the assertion follows.
\end{proof}

Similar to the proof of Theorem \ref{the4.1}, using Lemma
\ref{lem3.2}, \ref{lem3.5}  and \ref{lem3.7}, we can prove Theorem \ref{the4.2}.

~~~~~~~~~~~~~~~~~~~~~~~~~~~~~~~~~~~~~~~~~~~~~~~~~~~~~~~~~~~~~~~~~~~~~~~~~~~~~~~~~~~~~~~~~~~~~~~~~~~~~~

\subsection{Asymptotic dynamics}

\par\noindent

In this subsection, we  analyze the dynamical behaviors of the two
classes of periodic solutions of Eq. \eqref{eq1.1} with respect to
parameter $e$ by using two lemmas.

\begin{Lemma}{\label{lem4.1a}}
\textit{Let $\mathfrak{N}_1\subseteq\mathfrak{N}$ be such that
$$\mathfrak{N}_1\cap\big(C_{T}^{1}\times
(e,+\infty)\big)\not=\emptyset,~~\text{for}~~e > 0.$$ Suppose there
exists $R^\dag>0$ satisfying
\begin{align}{\label{eq4.4}}
  x(t;e)\leq R^\dag,\quad \text{for~}t\in [0,T],\quad (x,e)\in\mathfrak{N}_1.
   \end{align}
Then
\begin{align}{\label{eq4.5}}
  \lim_{e\to +\infty}\sup\big\{\|x(\cdot;\tau)\|_\infty:(x,\tau)\in\mathfrak{N}_1,~\tau\geq e\big\}=0.
   \end{align}}
\end{Lemma}

\begin{proof}
If not, assume that there exist
$\{(x_n,e_n)\}_{n=1}^{+\infty}\subseteq\mathfrak{N}_1$ and $r_1>0$
such that
\begin{align}{\label{eq4.6}}
  \lim_{n\to +\infty}e_n=+\infty,~ ~\|x_n\|_\infty\geq r_1,\quad \text{for~}n\in \mathbb{N}.
   \end{align}
Let $t_{M}\in[0,T]$ be such that
$M_n:=x_n(t_M)=\max\{x_n(t):t\in[0,T]\}$ for $n\in \mathbb{N}$. Clearly, $x_n'(t_M)=0$
 for all $n\in \mathbb{N}$. In view of \eqref{eq3.3a}
 \begin{equation}{\label{eq4.7}}
(\phi_{p(t)}(x_n'(t)))'|_{t=t_M}\leq0.
\end{equation}
Therefore,
$$\begin{aligned}
 e_n&=(\phi_{p(t)}(x_n'(t)))'|_{t=t_M}+f(x_{n}(t_M))x'_{n}(t_M)
 +\mu(t_M)x_{n}^\delta(t_M)+\frac{b(t_{M})}{x^\rho_{n}(t_M)}\\
      &\leq \|\mu\|_\infty M_n^\delta
      +\frac{\|b\|_\infty}{M_n^{\rho}},\quad \text{for~}n\in \mathbb{N}.
\end{aligned}$$
It follows from \eqref{eq4.4} and the second inequality of
\eqref{eq4.6} that
$$
e_n\leq \|\mu\|_\infty (R^\dag)^\delta
+\frac{\|b\|_\infty}{r^{\rho}_1}<+\infty,\quad \text{for~}n\in
\mathbb{N}.
$$
which is a contradiction with \eqref{eq4.6}. Hence, \eqref{eq4.5}
is satisfied.
\end{proof}

Applying Lemma \ref{lem3.3} and Lemma 5.5 in \cite{Yu2024}, we get
the following conclusion.
\begin{Lemma}{\label{lem4.2a}}
\textit{Let $\mathfrak{N}_1\subseteq\mathfrak{N}$ be such that
$$\mathfrak{N}_1\cap\big(C_{T}^{1}\times
(e,+\infty)\big)\not=\emptyset,~~\text{for}~~ e>0.$$ Suppose there exists
$r>0$ satisfying
\begin{align*}
 \|x(t;e)\|_\infty\geq r,\quad \text{for~}t\in [0,T],\quad (x,e)\in\mathfrak{N}_1.
   \end{align*}
Then
\begin{align*}
  \lim_{e\to +\infty}\inf\big\{\min\{x(t;\tau):t\in[0,T]\}:(x,\tau)\in\mathfrak{N}_1,\tau\geq e\big\}=+\infty.
   \end{align*}}
\end{Lemma}

{\bf The proof of asymptotic behaviors of periodic solutions.}
From the results of the previous subsection, Eq. \eqref{eq1.1} admits two families of positive $T$-periodic solutions $x_1(t;e)$ and $x_2(t;e)$ for
$e>H_\xi$. Here, $x_1(t;e)$ and $x_2(t;e)$  are chosen as in Step 3 with $\beta(\cdot;e)\equiv\xi$, and belong to $\Omega_2$ and $\Omega_4$, respectively.
This implies
\begin{equation}{\label{eq4.10a}}
\left(\frac{b_*}{2e+K}\right)^{1/\rho}
<x_1(t;e)<\xi,~~
\left(\frac{b_*}{2e+K}\right)^{1/\rho}
<x_2(t;e)<\mathcal V(1+e)^{1/\delta},
~~t\in[0,T].
\end{equation}
where $\xi$ is defined in step 1 of the above subsection. Then, we
give
\begin{equation}{\label{eq4.10}}
x_1(t;e)<\xi,~~~~\mbox{for}~t\in[0,T]~\mbox{and}~e>H_\xi.
\end{equation}
Further, we obtain from Lemma \ref{lem4.1a} that
$$ \lim_{e\to +\infty}x_1(t;e)=0,~~\mbox{for}~t\in[0,T].$$
For another positive $T$-periodic solution
$x_2(t;e)$, one has
\begin{equation}{\label{eq4.11}}
\|x_2(t;e)\|_\infty>\xi,~~~~\mbox{for}~t\in[0,T]~\mbox{and}~e>H_\xi.
\end{equation}
We obtain from Lemma \ref{lem4.2a} that
$$\lim_{e\to+\infty}\min_{t\in[0,T]}x_2(t;e)=+\infty.$$
Thus, \eqref{eq4.1} holds.

Next, we prove that \eqref{eq4.2} and \eqref{eq4.3} are satisfied.
For $e>H_\xi$, $x_j(t;e)~(j=1,2)$ constitute positive $T$-periodic solutions of Eq. \eqref{eq1.1}, then
\begin{align}{\label{eq4.12}}
 (\phi_{p(t)}(x'_{j}(t;e)))'+f(x_{j}(t;e))x'_{j}(t;e)
 +\mu(t)x_{j}^\delta(t;e)+\frac{b(t)}{x^\rho_{j}(t;e)}=e,\quad  \text{for~}t\in[0,T].
 \end{align}
We first claim that \eqref{eq4.2} holds. Let $t^{1}_{M}\in[0,T]$ satify $x_1(t^{1}_{M};e):=\max\{x_1(t;e):t\in[0,T]\}$. Then $x_1'(t^{1}_{M};e)=0$ and
$(\phi_{p(t)}(x_1'(t;e)))'|_{t=t^1_{M}}\leq 0$ from \eqref{eq3.3a}.
Then, we give from \eqref{eq4.10} and \eqref{eq4.12} that
$$\begin{aligned}
 e&\leq \|\mu\|_\infty\|x_1(\cdot;e)\|_\infty^\delta
 +\frac{\|b\|_\infty}{\|x_1(\cdot;e)\|^{\rho}_\infty}\\
      &\leq \|\mu\|_\infty\xi^\delta
 +\frac{\|b\|_\infty}{\|x_1(\cdot;e)\|^{\rho}_\infty},
\end{aligned}$$
which leads to
$$
\|x_1(\cdot;e)\|_\infty\leq\left(\frac{\|b\|_\infty}
{e-\|\mu\|_\infty\xi^\delta}\right)^{\frac{1}{\rho}},\quad
\text{provided}~e>\max\{H_\xi,\|\mu\|_\infty\xi^\delta\}.
$$
Further, we give
\begin{align*}
\nonumber \lim_{e\to+\infty}\sup \|x_1(\cdot;e)\|_\infty\cdot
e^{\frac{1}{\rho}}
 &\leq\lim_{e\to+\infty}\sup\left(\frac{\|b\|_\infty}{e-\|\mu\|_\infty\xi^\delta}\right)^{\frac{1}{\rho}}
\cdot e^{\frac{1}{\rho}}\\
 \nonumber &\leq \|b\|_\infty^{\frac{1}{\rho}}\lim_{e\to+\infty}\sup
 \left(\frac{e}{e-\|\mu\|_\infty\xi^{\delta}}\right)^{\frac{1}{\rho}}\\
 &=\|b\|_\infty^{\frac{1}{\rho}},\quad  \text{provided}~e>\max\{H_\xi,\|\mu\|_\infty\xi^\delta\}.
\end{align*}
On the other hand, we get from \eqref{eq4.10a} that
\begin{equation*}
\begin{split}
\lim_{e\to+\infty}\inf \|x_1(\cdot;e)\|_\infty\cdot
e^{\frac{1}{\rho}}\geq& \lim_{e\to+\infty}\inf
\left(\frac{b_*}{2e+\mathcal{K}}\right)^{\frac{1}{\rho}}\cdot
e^{\frac{1}{\rho}}\\
=&(b_*)^{\frac{1}{\rho}}\lim_{e\to+\infty}\inf\left(\frac{e}{2e+\mathcal{K}}\right)^{\frac{1}{\rho}}
=\left(\frac{b_*}{2}\right)^{\frac{1}{\rho}}.
\end{split}
\end{equation*}
This shows that \eqref{eq4.2} is fulfilled.

Finally, we establish a more precise asymptotic formula for
$x_2(\cdot;e)$, which in particular yields \eqref{eq4.3}. Set
$$M_e:=\max_{t\in[0,T]}x_2(t;e),~~m_e:=\min_{t\in[0,T]}x_2(t;e).$$
For $e>H_\xi$, since $M_e\geq\xi$.
Lemma \ref{lem4.2a} therefore gives
$$m_e\to+\infty~~\text{as }e\to+\infty.$$
In particular, $M_e\to+\infty$. Applying Lemma \ref{lem3.3}
along an arbitrary sequence $e_n\to+\infty$, we obtain
$$\frac{m_e}{M_e}\to1~~\text{as }e\to+\infty.$$
Consequently,
$$0\le1-\frac{x_2(t;e)}{M_e}\le1-\frac{m_e}{M_e}\to0$$
uniformly for $t\in[0,T]$.

Integrating \eqref{eq4.12} with $j=2$ over $[0,T]$ and using
periodicity, we obtain
$$\int_0^T\mu(t)x_2^\delta(t;e)\,dt+\int_0^T\frac{b(t)}{x_2^\rho(t;e)}\,dt=Te.$$
Dividing this identity by $TM_e^\delta$ yields
$$\frac{e}{M_e^\delta}=\frac1T\int_0^T\mu(t)
\left(\frac{x_2(t;e)}{M_e}\right)^\delta\,dt
+\frac1{TM_e^\delta}\int_0^T\frac{b(t)}{x_2^\rho(t;e)}\,dt.$$
The uniform convergence established above implies
$$
\frac1T\int_0^T
\mu(t)\left(\frac{x_2(t;e)}{M_e}\right)^\delta\,dt
\to\bar\mu.
$$
Moreover,
$$0\le\frac1{TM_e^\delta}
\int_0^T\frac{b(t)}{x_2^\rho(t;e)}\,dt\le
\frac{\|b\|_\infty}{M_e^\delta m_e^\rho}
\to0.$$
It follows that
$$\frac{e}{M_e^\delta}\to\bar\mu.$$
Since $\bar\mu>0$, we conclude that
$$M_e e^{-\frac{1}{\delta}}\to\bar\mu^{-\frac{1}{\delta}}.$$
Combining this limit with
$x_2(t;e)/M_e\to1$ uniformly on $[0,T]$, we obtain
$$\lim_{e\to+\infty}\max_{t\in[0,T]}
\left|x_2(t;e)e^{-\frac{1}{\delta}}-\bar\mu^{-\frac{1}{\delta}}\right|=0.$$
Thus, \eqref{eq4.3} follows.
~~~~~~~~~~~~~~~~~~~~~~~~~~~~~~~~~~~~~~~~~~~~~~~~~~~~~~~~~~$\Box$

\subsection{The stability of periodic solutions}

\par\noindent

This subsection is devoted to the proof of Theorem \ref{the4.1aa}. We use perturbation estimates to establish the instability of the small periodic solution and Floquet multipliers to prove the local asymptotic stability of the large periodic solution. The stability of the degenerate constant solution is established by a Lyapunov function method in Appendix B.

For convenience, we introduce
$$l(t,x)=\mu(t)x^\delta+\frac{b(t)}{x^\rho},~~q(t)=\frac{p(t)}{p(t)-1},$$
Write $\Phi(t,y)=\operatorname{sgn}(y)|y|^{q(t)-1}$ for $y\ne0$ and
$\Phi(t,0)=0$. Let $F$ be a primitive of $f$. With $y=\phi_{p(t)}(x')$ and $z=y+F(x)$, the equation becomes
\begin{equation}{\label{eq4.13aa}}
\begin{cases}
x'=\Phi(t,z-F(x)),\\
z'=e-l(t,x).
\end{cases}
\end{equation}
When $p(t)>2$, the derivative of $\Phi(t,\cdot)$ can be infinite at zero.
Next, to handle this difficulty, we introduce a bounded truncation of the slope and study the corresponding variational systems in the following lemma.

\begin{Lemma}{\label{lem4.3aa}}
Let $x_*$ be a positive $T$-periodic solution of
\eqref{eq1.1}. Set
$$y_*(t)=\phi_{p(t)}(x_*'(t)),~~
z_*(t)=y_*(t)+F(x_*(t)),$$
where $F'=f$. Assume that $f\in C^1((0,\infty))$
and $f\geq m>0$ on an open interval containing
the range of $x_*$. Define
$$a(t):=
\begin{cases}
(q(t)-1)|y_*(t)|^{q(t)-2},& y_*(t)\neq0,\\
+\infty, & y_*(t)=0,\ q(t)<2,\\
1,& y_*(t)=0,\ q(t)=2,\\
0,& y_*(t)=0,\ q(t)>2.
\end{cases}$$
For $N\geq1$, let $a_N(t)=\min\{a(t),N\}$,
and let $S_N(t)$ be the fundamental matrix of
\begin{equation}{\label{eq4.13bb}}
\begin{cases}
 u'=a_N(t)(w-f(x_*(t))u),\\
 w'=-l_x(t,x_*(t))u,
\end{cases}
\end{equation}
where $u$ and $w$ denote the components of the
linearized perturbation. Hence the Poincar\'e map $\mathcal P_T$ associated
with \eqref{eq4.13aa} is Fr\'echet differentiable at
$(x_*(0),z_*(0))$, and
$$D\mathcal P_T(x_*(0),z_*(0))=S(T):=\lim_{N\to\infty}S_N(T).$$
Moreover,
$$\det S(T)=\exp\left(-\int_0^T f(x_*(t))a(t)\,dt\right),~~\exp(-\infty):=0.$$
\end{Lemma}

\begin{proof}
The proof of Lemma~\ref{lem4.3aa} is given in Appendix~A.
\end{proof}

\begin{theorem}{\label{the4.4}}
Let $x$ be a positive $T$-periodic solution of \eqref{eq1.1} satisfying the assumptions of Lemma~\ref{lem4.3aa}. Then the following assertions hold.
\begin{enumerate}
\item[\textup{(i)}] If $l_x(t,x(t))<0$ for every $t$, then $x$ is unstable.
\item[\textup{(ii)}] If $l_x(t,x(t))\geq0$ for every $t$,
$0<\int_0^T l_x(t,x(t))\,dt<2m$, and $\int_0^T a(t)\,dt>0$, then $x$ is locally
asymptotically stable.
\end{enumerate}
\end{theorem}

\begin{proof}

{\bf Proof of (i).}
Let
$$z_*(t)=\phi_{p(t)}(x'(t))+F(x(t)).$$
Since $l_x(t,x(t))<0$ and $x$ is $T$-periodic, there exists $\kappa>0$ such that, in a sufficiently small neighborhood of the periodic solution,
$$l_x(t,\xi)\leq-\kappa.$$
We choose this neighborhood so that
$m\leq f(\xi)\leq M_f$
for some constant $M_f>0$.

Let $(\widetilde{x},\widetilde{z})$ be a solution
starting near $(x(0),z_*(0))$, and set
$$u=\widetilde{x}-x,~~w=\widetilde{z}-z_*.$$
Choose the initial values
$$u(0)=0,\qquad w(0)=\varepsilon>0.$$
As long as $(\widetilde{x},\widetilde{z})$
remains in the chosen neighborhood, we have
$$w'=-\left(l(t,x+u)-l(t,x)\right)\geq\kappa u~~\text{whenever }u\geq0.$$
Moreover, the first equation of the system gives
$$u'=\Phi(t,z_*+w-F(x+u))-\Phi(t,z_*-F(x)).$$
Since $\Phi(t,\cdot)$ is strictly increasing,
$$\operatorname{sgn}(u')=
\operatorname{sgn}\bigl(w-F(x+u)+F(x)\bigr).$$
In particular, whenever $u=0$ and $w\geq\varepsilon$,
we have $u'>0$. Starting from
$u(0)=0$ and $w(0)=\varepsilon$, this shows that
$u(t)\geq0~\text{and}~ w(t)\geq\varepsilon$
as long as the solution remains in the
chosen neighborhood. Indeed, while $u\geq0$,
we have $w'\geq0$, so $w$ cannot decrease below
$\varepsilon$; at $u=0$, the inequality $u'>0$
prevents $u$ from becoming negative.

We next show that $u$ must become positive by
a fixed amount. If
$0\leq u(t)\leq\frac{\varepsilon}{2M_f}$,
the mean value theorem gives
$$F(x+u)-F(x)\leq M_fu\leq\frac{\varepsilon}{2}.$$
Since $w\geq\varepsilon$, it follows that
$$w-F(x+u)+F(x)\geq\frac{\varepsilon}{2}.$$
The arguments of $\Phi$ remain in a compact
interval while the solution stays in the chosen
neighborhood. By the strict monotonicity of
$\Phi(t,\cdot)$, its continuity and the periodicity
in $t$, there exists $c_\varepsilon>0$ such that
$$u'\geq c_\varepsilon~~\text{whenever}~
0\leq u\leq\frac{\varepsilon}{2M_f}.$$
Consequently, unless the solution has already
left the neighborhood, $u$ reaches
$\frac{\varepsilon}{2M_f}$ in finite time. At this
value, the same inequality gives $u'>0$,
so $u$ cannot cross this level downwards.
Since $u\geq \frac{\varepsilon}{2M_f}$ and $w'\geq\kappa u$,
we obtain
$$w'\geq\kappa u\geq\frac{\kappa\varepsilon}{2M_f}>0.$$
Hence solutions starting arbitrarily close to
$(x(0),z_*(0))$ eventually leave this neighborhood.
Therefore, the periodic solution $x$ is unstable.
\hfill$\square$

{\bf Proof of (ii).}
Set
$$G:=\int_0^T l_x(t,x(t))\,dt,~~
a_N(t):=\min\{a(t),N\},~~N\geq1.$$
For $0\leq s\leq1$, consider the linear system
\begin{equation}{\label{eq4.15aa}}
 u'=a_N(t)(w-f(x(t))u),~~w'=-s l_x(t,x(t))u .
\end{equation}

Let $M_{N,s}$ be the matrix that maps the initial
value $(u(0),w(0))$ to $(u(T),w(T))$ for
\eqref{eq4.15aa}. By Lemma \ref{lem4.3aa}, we deduce that
$M_{N,1}\longrightarrow M$,
where $M$ is the derivative of the time-$T$
solution map at the periodic solution in the
$(x,z)$-coordinates.

The coefficient matrix of \eqref{eq4.15aa} is
$$B_{N,s}(t)=
\begin{pmatrix}
-f(x(t))a_N(t)&a_N(t)\\
-sl_x(t,x(t))&0
\end{pmatrix}.$$
Its trace is $-f(x(t))a_N(t)$. Therefore, Liouville's
formula gives
$$\det M_{N,s}=D_N:=\exp\left(-\int_0^T f(x(t))a_N(t)\,dt\right).$$
Since $a_N(t)\longrightarrow a(t)$, the monotone
convergence theorem yields
$$\det M=D:=\lim_{N\to\infty}D_N\in[0,1].$$

We now derive estimates for solutions of
\eqref{eq4.15aa}. These estimates will be used to show
that neither $1$ nor $-1$ is an eigenvalue of
$M_{N,s}$ for $s>0$, or of $M$. Set
$f^*:=\max_{t\in[0,T]}f(x(t))$.
Since $m\leq f(x(t))\leq f^*$, for $0\leq r\leq t$
define
$$d_N(r,t):=\exp\left(-\int_r^t f(x(\tau))a_N(\tau)\,d\tau\right).$$
Solving the first equation of \eqref{eq4.15aa} by
the integrating factor, we obtain
$$u(t)=d_N(r,t)u(r)+\int_r^t d_N(\tau,t)a_N(\tau)w(\tau)\,d\tau.$$
Moreover,
$$\int_r^t d_N(\tau,t)f(x(\tau))a_N(\tau)\,d\tau=1-d_N(r,t).$$
Indeed, this follows by differentiating
$d_N(\tau,t)$ with respect to $\tau$.

Using $f(x(t))\geq m$, the above identities give
$$|u(t)|\leq d_N(r,t)|u(r)|+\frac{1-d_N(r,t)}{m}\sup_{\tau\in[r,t]}|w(\tau)|.$$
If $w(\tau)\geq b>0$ on $[r,t]$, then
$f(x(\tau))\leq f^*$ gives the lower estimate
$$u(t)\geq d_N(r,t)u(r)+\frac{1-d_N(r,t)}{f^*}b.$$
The estimates in Step 3 of the proof of Lemma \ref{lem4.3aa} apply on $[0,3T]$
with $l_x(t,x(t))$ replaced by $sl_x(t,x(t))$. Since $|sl_x(t,x(t))|\leq |l_x(t,x(t))|$ for $0\leq s\leq1$,
the resulting bound for the fundamental matrices of \eqref{eq4.15aa} is uniform
in both $N$ and $s$.

Suppose that one of the matrices under consideration
has a real eigenvector $h\neq0$ corresponding to an
eigenvalue $\lambda\in\{-1,1\}$.
First, suppose that $M_{N,s}h=\lambda h$ for some
$N\geq1$ and $s>0$. Let $(u,w)$ be the solution of
\eqref{eq4.15aa} with initial value $(u(0),w(0))=h$.
Since the coefficients of \eqref{eq4.15aa} are
$T$-periodic, the solution satisfies
$$(u(t+T),w(t+T))=\lambda(u(t),w(t)).$$
Indeed, the matrix $M_{N,s}$ maps the initial value
at $t=0$ to the value at $t=T$, and the same
relation holds after each period.

We now consider the case $Mh=\lambda h$. Take
$s=1$, and let $Y_N(t)$ be the fundamental matrix
of \eqref{eq4.15aa}, with $Y_N(0)=I$. Write
$$Y_N(t)h=
\begin{pmatrix}
u_N(t)\\w_N(t)
\end{pmatrix}.$$
By Step 3 of the proof of Lemma \ref{lem4.3aa} with $L=3T$, we have
$M_{N,1}\to M$, $u_N(t)\to u(t)$ for every $t\in[0,3T]$,
and $w_N\to w$ uniformly on $[0,3T]$.
For $0\leq t\leq2T$, the periodicity of the
coefficients gives
$$Y_N(t+T)h-\lambda Y_N(t)h=Y_N(t)(M_{N,1}-M)h
\longrightarrow0$$
uniformly in $t$, since $Y_N(t)$ is uniformly
bounded on $[0,2T]$ and $M_{N,1}\to M$.
Passing to the limit, we obtain
$$(u(t+T),w(t+T))=\lambda(u(t),w(t)).$$
Finally, passing to the limit in the integral
equation for $w_N$ gives
$$w(t)=w(0)-\int_0^t l_x(\tau,x(\tau))u(\tau)\,d\tau.$$
Consequently, $w$ is absolutely continuous and
satisfies
$$w'(t)=-l_x(t,x(t))u(t)~~\text{for almost every }t.$$

Set
$$W:=\max_{t\in[0,3T]}|w(t)|,~~U:=\sup_{t\in[0,3T]}|u(t)|.$$
For $2T\leq t\leq3T$, take $r=t-2T$ in
the upper estimate obtained above. Since $f(x(t))$ and
$a_N(t)$ are $T$-periodic, we have
$$d_N(t-2T,t)=\exp\left(-\int_{t-2T}^t f(x(\tau))a_N(\tau)\,d\tau\right)=D_N^2.$$
For a solution corresponding to $M_{N,s}$,
the relation
$$u(t+T)=\lambda u(t),\qquad \lambda\in\{-1,1\},$$
implies $u(t-2T)=u(t)$. Hence,
$$|u(t)|\leq D_N^2|u(t)|+(1-D_N^2)\frac{W}{m}.$$
Since $D_N<1$, we obtain
$|u(t)|\leq\frac{W}{m}$.
For the limiting solution, we first apply the same
estimate to the approximating solutions
$(u_N,w_N)$ and then let $N\to\infty$.
Since $D_N\to D$, the resulting estimate is
$$|u(t)|\leq D^2|u(t)|+(1-D^2)\frac{W}{m}.$$
The assumption $\int_0^T a(t)\,dt>0$ and
$f(x(t))\geq m>0$ imply $D<1$. Therefore, $U\leq\frac{W}{m}$.

We next show that $w$ cannot remain strictly
positive on $[0,3T]$ in the periodic case.
Suppose otherwise, and put $w_*:=\min_{t\in[0,3T]}w(t)>0$.
For a solution corresponding to $M_{N,s}$,
the lower estimate on the interval
$[t-2T,t]$ gives
$$u(t)\geq D_N^2u(t-2T)+(1-D_N^2)\frac{w_*}{f^*}.$$
Since $u(t-2T)=u(t)$, we obtain $u(t)\geq\frac{w_*}{f^*}$.

For the limiting solution, the uniform convergence
$w_N\to w$ implies that $w_N(t)\geq\frac{w_*}{2}~~\text{on }[0,3T]$
for all sufficiently large $N$. Applying the
same lower estimate to $(u_N,w_N)$ and passing
to the limit, we obtain
$$u(t)\geq D^2u(t-2T)+(1-D^2)\frac{w_*}{2f^*}.$$
Consequently,
$$u(t)\geq\frac{w_*}{2f^*}>0,~~2T\leq t\leq3T.$$

The case where $w$ is strictly negative is reduced
to the positive case by replacing $h$ with $-h$.
Thus, if $w$ has no zero, we may assume that
$w>0$. In the periodic case, $u(t+T)=u(t)$,
so the above lower bound also holds on $[0,T]$.
Since $w'=-gu$ almost everywhere, Using $w'(t)=-s\,l_x(t,x(t))u(t)$, with $s=1$ in the limiting case, we obtain
$$w(T)-w(0)=-s\int_0^T l_x(t,x(t))u(t)\,dt\leq-\frac{sw_*}{2f^*}\int_0^Tl_x(t,x(t))\,dt
=-\frac{sw_*G}{2f^*}<0.$$
This contradicts $w(T)=w(0)$. Therefore, in the
periodic case, $w$ must have a zero. In the antiperiodic case, the relation
$w(T)=-w(0)$ already guarantees a zero of $w$ on $[0,T]$.

Choose $t_0\in[0,T]$ such that $|w(t_0)|=W$.
Such a choice is possible because $|w(t+T)|=|w(t)|$. We consider the interval
$[t_0,t_0+T]$.
If $w$ is antiperiodic, then $w(t_0+T)=-w(t_0)$,
and hence
$$\int_{t_0}^{t_0+T}|w'(t)|\,dt\geq |w(t_0+T)-w(t_0)|=2W.$$
If $w$ is periodic, the result proved above
shows that $w$ has a zero in every interval
of length $T$. Since $w(t_0+T)=w(t_0)$, we
again obtain
$$\int_{t_0}^{t_0+T}|w'(t)|\,dt\geq2W.$$
Thus, in either case,
$$2W\leq\int_{t_0}^{t_0+T}|w'(t)|\,dt
=s\int_{t_0}^{t_0+T}l_x(t,x(t))|u(t)|\,dt
\leq sGU\leq\frac{sG}{m}W.$$
For the limiting system, we take $s=1$.
Since $0<s\leq1$ and $G<2m$, we have $\frac{sG}{m}<2$. Therefore, the above inequality is possible only if $W=0$. The estimate $U\leq \frac{W}{m}$
then gives $U=0$. Consequently, $u=w=0$, which contradicts the assumption $h\neq0$.
Thus neither $1$ nor $-1$ is an eigenvalue of $M_{N,s}$ for $s>0$, or of $M$.
The argument also applies when $D=0$.

It remains to show that all eigenvalues of
$M_{N,1}$ and $M$ lie inside the unit circle.
Fix $N\geq1$. When $s=0$, system \eqref{eq4.15aa}
becomes
\begin{equation*}
\begin{cases}
u'=a_N(t)(w-f(x(t))u),\\
w'=0.
\end{cases}
\end{equation*}
Its monodromy matrix has eigenvalues $D_N$ and $1$.
The eigenvalue $1$ corresponds to the periodic
solution $(u_0(t),1)$, where $u_0$ satisfies
$$u_0'(t)+f(x(t))a_N(t)u_0(t)=a_N(t),~~u_0(T)=u_0(0).$$
Applying the lower estimate obtained above over
one period, we have
$$u_0(t)\geq D_Nu_0(t-T)+\frac{1-D_N}{f^*}.$$
Since $u_0$ is periodic and $D_N<1$, it follows
that
$u_0(t)\geq\frac{1}{f^*}>0$.
The coefficient matrix of \eqref{eq4.15aa} depends
linearly on $s$, so its monodromy matrix is
differentiable with respect to $s$. Since
$D_N\neq1$, the eigenvalue $1$ at $s=0$ is simple.
It therefore extends to a differentiable
eigenvalue $\lambda(s)$ for small $s$, with
$\lambda(0)=1$.

Let $(u_s,w_s)$ be the corresponding solution,
normalized by $w_s(0)=1$.
Then $w_s(T)=\lambda(s)$. Integrating the second
equation of \eqref{eq4.15aa}, we obtain
$$\lambda(s)=1-s\int_0^T l_x(t,x(t))u_s(t)\,dt.$$
Differentiating at $s=0$ gives
$$\lambda'(0)=-\int_0^T l_x(t,x(t))u_0(t)\,dt<0,$$
where the strict inequality follows from
$u_0(t)\geq \frac{1}{f^*}$ and $G>0$.
Consequently,
$$0<\lambda(s)<1$$
for all sufficiently small $s>0$.

The product of the two eigenvalues of $M_{N,s}$ is its determinant, which equals $D_N$ for every $s\in[0,1]$. Thus the other eigenvalue is $\frac{D_N}{\lambda(s)}$. Since $D_N<1$ and $\lambda(s)\to1$ as $s\to0$, this eigenvalue
also lies in $(0,1)$ for sufficiently small
$s>0$.

We now consider all $s\in(0,1]$. The determinant
of $M_{N,s}$ remains equal to $D_N<1$. If its eigenvalues are nonreal, they form a
conjugate pair, and each has modulus $\sqrt{D_N}<1$.
If a real eigenvalue reaches the unit circle,
it must equal $1$ or $-1$. Both possibilities
have already been excluded for every $s>0$.
Since the eigenvalues depend continuously on $s$,
they cannot leave the unit circle's interior.
Hence both eigenvalues of $M_{N,1}$ lie strictly
inside the unit circle.

By Lemma \ref{lem4.3aa}, $M_{N,1}\to M$. Therefore, every eigenvalue of $M$ has modulus at most $1$. Since $\det M=D<1$, the matrix $M$ cannot have a nonreal conjugate pair of eigenvalues with modulus $1$. Moreover, the preceding argument has already excluded the eigenvalues $1$ and $-1$ for $M$. Thus all eigenvalues of $M$ lie strictly inside the unit circle.

Finally, since all eigenvalues of $M$ have modulus
less than $1$, there exists an equivalent norm on
$\mathbb R^2$ such that $\|M\|<1$.
Let $\mathcal P_T$ denote the time-$T$ map and
let $p_*=(x_*(0),z_*(0))$ be its fixed point.
By the Fr\'echet differentiability established
in Lemma \ref{lem4.3aa},
$$\mathcal P_T(p_*+\xi)-p_*=M\xi+o(\|\xi\|).$$
Choose $\zeta$ with $\|M\|<\zeta<1$. For all sufficiently
small $\xi$, we have
$$\|\mathcal P_T(p_*+\xi)-p_*\|\leq \zeta\|\xi\|.$$
Applying this estimate repeatedly, we obtain
$$\|\mathcal P_T^n(p_*+\xi)-p_*\|\leq \zeta^n\|\xi\|.$$
Thus solutions starting sufficiently close to the periodic solution converge exponentially to it at times $nT$. By Lemma \ref{lem4.3aa}, the solution map on $[0,T]$ satisfies a uniform Lipschitz estimate with respect to the initial value. Therefore, the convergence at times $nT$ also implies convergence
for all $t\geq0$. Hence the periodic solution is locally asymptotically stable.
\end{proof}

We now apply Theorem \ref{the4.4} to establish the stability conclusions of Theorem \ref{the4.1aa}.

{\bf Proof of Theorem \ref{the4.1aa}}

\noindent\textbf{Step 1. Instability of the Small Solution.}

Let
$$b_*:=\min_{[0,T]}b>0,~~\mu_*:=\min_{[0,T]}\mu>0.$$
For $x>0$, we have
$$x^{\rho+1}l_x(t,x)=\delta\mu(t)x^{\delta+\rho}-\rho b(t).$$
By Theorem \ref{the4.1}, $x_1(\cdot;e)\to0$ uniformly.
Consequently,
$$\delta\mu(t)x_1(t;e)^{\delta+\rho}-\rho b(t)\leq
\delta\|\mu\|_\infty\|x_1(\cdot;e)\|_\infty^{\delta+\rho}-\rho b_*<0$$
for all sufficiently large $e$.
Thus $l_x(t,x_1(t;e))<0$ for every $t$.
Theorem \ref{the4.4}(i) then gives instability, with no
restriction on $T$.

\medskip
\noindent\textbf{Step 2. Stability of the Large Solution.}

For the large solution, put $L_e:=\min_{[0,T]}x_2(\cdot;e)$.
Since $L_e\to\infty$, we have
$$x_2(t;e)^{\rho+1}l_x(t,x_2(t;e))=\delta\mu(t)x_2(t;e)^{\delta+\rho}
-\rho b(t)
\geq\delta\mu_*L_e^{\delta+\rho}
-\rho\|b\|_\infty>0$$
for all sufficiently large $e$. Hence $l_x(t,x_2(t;e))>0$.

If $0<\delta<1$, then
$$0<\int_0^T l_x(t,x_2(t;e))\,dt\leq
\delta T\|\mu\|_\infty L_e^{\delta-1}\longrightarrow0.$$

If $\delta=1$, then
$$\int_0^T l_x(t,x_2(t;e))\,dt=\int_0^T\mu(t)\,dt-\rho\int_0^T
b(t)x_2(t;e)^{-\rho-1}\,dt<\int_0^T\mu(t)\,dt\leq2m.$$
The second integral is strictly positive. Thus
the required strict upper bound also holds when
$\int_0^T\mu(t)\,dt=2m$.

It remains to verify the condition $\int_0^T a(t)\,dt>0$ in
Theorem~4.4(ii). If $x_2$ is nonconstant, then $x_2'$ is nonzero on
some open interval. On this interval, its momentum
$y_*(t)=\phi_{p(t)}(x_2'(t))$ is nonzero, so $a(t)>0$ by Lemma~\ref{lem4.3aa}.
If $x_2$ is constant, then $y_*(t)=0$ for all $t$. If $p(t_0)>2$
for some $t_0$, continuity of $p$ gives an interval on which $p(t)>2$
and hence $a(t)=+\infty$. If the set $\{t\in[0,T]:p(t)=2\}$ has
positive measure, then $a(t)=1$ on that set. In each of these cases,
$\int_0^T a(t)\,dt>0$, and Theorem~\ref{the4.4}(ii) yields the local
asymptotic stability of $x_2$.

\medskip
\noindent\textbf{Step 3. The Remaining Constant-Solution Case.}

The only remaining case is a constant solution
$x_2=R$ with $p\leq2$ everywhere and $p<2$
almost everywhere. Since $p_*\leq2$ in this
case, the condition $\delta<p_*-1$ gives $0<\delta<1$.

Suppose that $x(t)\equiv R_1$ and $x(t)\equiv R_2$ are two distinct positive constant solutions corresponding to the parameter values $e_1$ and $e_2$, respectively. Then
$$\mu(t)R_j^{\delta+\rho}+b(t)=e_jR_j^\rho,~~j=1,2.$$
Subtracting these two equalities gives
$$\mu(t)(R_1^{\delta+\rho}-R_2^{\delta+\rho})
=e_1R_1^\rho-e_2R_2^\rho.$$
Since $R_1\neq R_2$, the coefficient of
$\mu(t)$ is nonzero. Hence $\mu$ is constant,
and the original equalities then show that
$b$ is also constant. Therefore, if either coefficient depends on
$t$, at most one parameter admits a constant solution. We may increase the lower bound on $e$ to exclude this possibility.

Finally, suppose that both coefficients are
constant. Write $G(r):=\mu r^\delta+br^{-\rho}$.
For a large constant solution
$x_2(\cdot;e)=R$, we have $G(R)=e,~\text{with}~ R\to\infty$,
and
$$0<G'(R)=\delta\mu R^{\delta-1}-\rho bR^{-\rho-1}\longrightarrow0.$$
For every fixed $T>0$, it follows that
$$TG'(R)<m\leq f(R)$$
for all sufficiently large $e$.

We can therefore apply Lemma \ref{lem A.1} with
$$u=x-R,~~g(u)=G(R+u)-G(R),~~d(u)=f(R+u).$$
The exponent condition in that lemma is
satisfied: $q\geq2$ everywhere and $q>2$
almost everywhere. Hence the large constant
solution is also locally asymptotically stable.
This completes the proof.

\section{Application to the MEMS}

In this section, we discuss the bifurcation and asymptotic dynamics
of periodic solutions to the MEMS (i.e. Eq. \eqref{eq5.1}).  It is
obvious that Eq. \eqref{eq5.1} is a special case of Eq.
\eqref{eq1.1}, setting
$$ f(u)\equiv \frac{c}{m},~~\mu(t)\equiv \frac{k}{m},~~b(t)=\frac{\varepsilon_0
AV^2(t)}{2m},~~T=\frac{2\pi}{\omega},~~\delta=1,~~\rho=2~~\mbox{and}~~e=\frac{kd}{m}.$$
One can readily verify that $b(t)=\frac{\varepsilon_0
A(v_{dc}+v_{ac}\cos\omega t)^2}{2m}>0$ for $v_{dc}>v_{ac}$.
Besides, $H_\xi$ reaches its minimal value at
$\xi=\left(\frac{\varepsilon_0
A(v_{dc}+v_{ac})^2}{k}\right)^{\frac{1}{3}}$, where $H_\xi$ is
defined in Theorem \ref{the4.1}, and
\begin{eqnarray}
0<\min_{\xi>0} H_\xi&=& \min_{\xi>0}\{\frac{k}{m}\xi+\frac{\varepsilon_0
A(v_{dc}+v_{ac})^2}{2m\xi^2}\}\nonumber\\
&=&\frac{3}{2m}(\varepsilon_0 Ak^2(v_{dc}+v_{ac})^2)^{\frac{1}{3}}.
\label{eq6.2}
\end{eqnarray}
Due to $e=\frac{kd}{m}$, we first take
$d$ as the parameter, while $k$ and $m$ are fixed. Then, we get from
\eqref{eq6.2} that the critical value $d_0$ satisfies $0<d_0\leq
\frac{3}{2}\left(\frac{\varepsilon_0 A
(v_{dc}+v_{ac})^2}{k}\right)^{\frac{1}{3}}.$ Hence, applying Theorem
\ref{the4.2}, the following result follows.
\begin{theorem}{\label{the6.1}}
\textit{Assume that $v_{dc}>v_{ac}$ holds. Then there exists a
positive constant $d_0\in(0, \frac{3}{2}\left(\frac{\varepsilon_0 A
(v_{dc}+v_{ac})^2}{k}\right)^{\frac{1}{3}}]$ such that}

\textit{$(i)$ for $d<d_{0}$, ~Eq. \eqref{eq5.1} admits no positive
$T$-periodic solution;}

\textit{$(ii)$ for $d=d_{0}$, ~Eq. \eqref{eq5.1} admits at least one
positive $T$-periodic solution;}

\textit{$(iii)$ for $d>d_{0}$, Eq. \eqref{eq5.1} admits at least
two positive $T$-periodic solutions $x_{1}(t;d)$ and $x_{2}(t;d)$.}
\end{theorem}

Next, we study dynamical behavior of periodic solutions
to \eqref{eq5.1} with $v_{dc}>v_{ac}$. Since $\delta\in(0, p_*-1)$,
one has that $p(t)>2$ on $[0,T]$. Hence, using Theorems
\ref{the4.1} and \ref{the6.1}, the following conclusion holds.
\begin{theorem}{\label{the6.2}}
\textit{Let $v_{dc}>v_{ac}$ and $p(t)>2$ for $t\in[0,T]$
. These two families of solutions exhibit the following dynamical
behavior as the parameters varies:
\begin{align*}
\lim_{d\to +\infty} x_1(t;d)=0,~~\mbox{and}~~\lim_{d\to
+\infty}x_2(t;d)=+\infty, \quad \text{for}~t\in[0,T];
\end{align*}
\begin{align*}
\left(\frac{\varepsilon_0A}{4k}\right)^{\frac{1}{2}}(v_{dc}-v_{ac})\leq
\liminf_{d\to +\infty} x_1(t;d) \cdot
d^{\frac{1}{2}}\leq\limsup_{d\to +\infty} x_1(t;d) \cdot
d^{\frac{1}{2}}\leq
\left(\frac{\varepsilon_0A}{2k}\right)^{\frac{1}{2}}(v_{dc}+v_{ac});
\end{align*}
\begin{align*}
\lim_{d\to+\infty}x_2(t;d)\cdot d^{-1}=1.
\end{align*}
Moreover, $x_1(\cdot;d)$ is unstable for all sufficiently large $d$. If $\omega\geq \frac{k \pi}{c}$, then $x_2(\cdot;d)$ is locally asymptotically stable for all sufficiently large $d$.}
\end{theorem}

\begin{Remark}{\label{rem5.1}}
Torres in 2015 \cite[P.18]{Torres}
proposed an open problem: {\it demonstrating the bifurcation of periodic
solutions to Eq.\eqref{eq1.2a} when $v_{dc}\leq v_{ac}$}, meaning that
weight term $b$ in Eq. \eqref{eq1.1} is nonnegative over
$[0,T]$, and features an indefinite attractive singularity. It is clear that
the indefinite attractive singular differential equations are more complex compared to the classical singularity of attractive type
(i.e., $b(t)>0$ for $t\in[0,T]$) in \cite{Cheng2025, Fonda, Godoy,
Gutierrez, Yu2024}. The primary difficulty lies in establishing a monotone
decreasing {\it a priori lower bound} for the periodic solutions of Eq. \eqref{eq1.1} regarding the parameter $e$, due to the
dominance of singular terms. In this paper, when $b_*=0$, the estimate in Lemma 3.2 no longer provides a uniform positive lower bound for positive periodic solutions,
so the present argument does not establish the AP-type result.
Extending the present results to the variable-exponent case
with $b\geq 0$ and $b_*=0$ requires further investigation.
\end{Remark}

\appendix

\section{Proof of Lemma \ref{lem4.3aa}}

\noindent\textbf{Step 1: Local Lipschitz Continuity of the Solution Map.}

Fix $L>0$ and consider a compact neighborhood of the
periodic solution $(x_*,z_*)$ on $[0,L]$, with the
$x$-coordinates contained in the interval where
$f\geq m>0$. Let $(x,z)$ and
$(\widetilde{x},\widetilde{z})$ be two solutions of
\eqref{eq4.13aa} in this neighborhood. Write
$$\Delta x=x-\widetilde{x},~~
\Delta z=z-\widetilde{z},~~
\Delta y=y-\widetilde{y},$$
where
$$y=z-F(x),~~
\widetilde{y}=\widetilde{z}-F(\widetilde{x}).$$
We also set
$$\Delta f=f(x)-f(\widetilde{x}),~~
\Delta l=l(t,x)-l(t,\widetilde{x}),~~
\Delta\Phi=\Phi(t,y)-\Phi(t,\widetilde{y}).$$
Since $F'=f\geq m>0$, the mean value theorem gives
$$m|\Delta x|
\leq |F(x)-F(\widetilde{x})|\leq |\Delta z|+|\Delta y|.$$
Subtracting the equations satisfied by the two
solutions, we obtain
$$(\Delta z)'=-\Delta l,~~
(\Delta y)'=-\Delta l-f(x)\Delta\Phi-(\Delta f)\widetilde{x}'.$$
The monotonicity of $\Phi(t,\cdot)$ implies
$$\operatorname{sgn}(\Delta y)\Delta\Phi\geq0.$$
Moreover, $\widetilde{x}'$, $f'$ and $l_x$ are bounded
in the chosen neighborhood. Hence, for almost every
$t\in[0,L]$,
$$\frac{d}{dt}\left(|\Delta z|+|\Delta y|\right)
\leq C\bigl(|\Delta z|+|\Delta y|\bigr),$$
where $C>0$ is independent of the two solutions.

Local existence follows from the continuity of the
vector field. By Gronwall's inequality,
$$|\Delta z(t)|+|\Delta y(t)|\leq e^{Ct}
\left(|\Delta z(0)|+|\Delta y(0)|\right).$$
This estimate gives uniqueness and Lipschitz
continuous dependence on the initial values.
Taking $(\widetilde{x},\widetilde{z})=(x_*,z_*)$
shows that solutions starting sufficiently close to
$(x_*(0),z_*(0))$ exist throughout $[0,L]$.
Finally, since $m\leq f(x)\leq M$ on the chosen interval,
both the coordinate transformation
$(x,z)\mapsto(y,z)=(z-F(x),z)$ and its inverse
are locally Lipschitz continuous.

\noindent\textbf{Step2:  Fr\'echet Differentiability of the Solution Map.}

Let $h>0$ and $\xi_h\in\mathbb R^2$ satisfy
$|\xi_h|=1$. Consider the solution $(x_h,z_h)$
of \eqref{eq4.13aa} with initial value
$$(x_h(0),z_h(0))=(x_*(0),z_*(0))+h\xi_h.$$
Set
$$y_h=z_h-F(x_h),~~y_*=z_*-F(x_*),$$
and define the difference quotients
$$U_h(t)=\frac{x_h(t)-x_*(t)}{h},
~~W_h(t)=\frac{z_h(t)-z_*(t)}{h}.$$
By the estimate established in Step 1, $U_h$ and
$W_h$ are uniformly bounded on $[0,L]$.

Set $$c(t):=f(x_*(t)),~~g(t):=l_x(t,x_*(t))=\delta\mu(t)x_*(t)^{\delta-1}-\rho b(t)x_*(t)^{-\rho-1}$$
and define
\begin{equation*}
c_h(t)=\int_0^1 f\left(x_*(t)+\theta(x_h(t)-x_*(t))\right)
\,d\theta,~~
g_h(t)=\int_0^1
l_x\left(t,x_*(t)+\theta(x_h(t)-x_*(t))\right)
\,d\theta.
\end{equation*}
These definitions give
$$F(x_h)-F(x_*)=c_h(x_h-x_*),~~l(t,x_h)-l(t,x_*)=g_h(x_h-x_*).$$
Moreover,
$$c_h\geq m,~~c_h\longrightarrow c\ \text{in }C^1([0,L]),
~~g_h\longrightarrow g\ \text{uniformly}.$$
Indeed, Step 1 gives $y_h\to y_*$ uniformly.
Consequently,
$$x_h'=\Phi(t,y_h)\longrightarrow \Phi(t,y_*)=x_*'$$
uniformly on $[0,L]$, which yields the stated
convergence of $c_h$ and $g_h$.

Next, let $A_h(t)$ denote the secant slope of
$\Phi(t,\cdot)$ between $y_*(t)$ and $y_h(t)$:
$$A_h(t)=
\begin{cases}
\displaystyle
\frac{\Phi(t,y_h(t))-\Phi(t,y_*(t))}
{y_h(t)-y_*(t)},& y_h(t)\neq y_*(t),\\
a(t),&y_h(t)=y_*(t).
\end{cases}$$
Then
$$A_h(t)\longrightarrow a(t)
~~\text{pointwise in }[0,+\infty],$$
and there exists a constant $C>0$, independent
of $h$ and $t$, such that
$$0\leq A_h(t)\leq C(1+a(t)).$$
To obtain this bound, we distinguish two cases.
If $q(t)\geq2$, the secant slopes are uniformly
bounded on compact intervals of the $y$-variable.
If $1<q(t)<2$ and $y_*(t)\neq0$, rescaling the
two arguments by $|y_*(t)|$ gives
$$A_h(t)\leq 2|y_*(t)|^{q(t)-2}.$$
For arguments of the same sign, this follows
from the concavity of $r^{q(t)-1}$ on
$[0,\infty)$. For arguments of opposite signs,
it follows from
$$\frac{1+r^{q(t)-1}}{1+r}\leq2,~~r\geq0.$$
Finally, since $\min_{t\in[0,T]}(q(t)-1)>0$,
the above estimates yield
$$0\leq A_h(t)\leq C(1+a(t)).$$

For $0\leq s\leq t\leq L$, define
$$K_h(s,t)=\exp\left(-\int_s^t c_h(\tau)A_h(\tau)\,d\tau\right),~~K(s,t)=\exp\left(-\int_s^t c(\tau)a(\tau)\,d\tau\right).$$
When $s=t$, set
$K_h(t,t)=K(t,t)=1$.
Since $c_h\geq m>0$ and $A_h\geq0$, we have
$$0\leq K_h(s,t)\leq1,~~0\leq K(s,t)\leq1.$$

We now show that
$$K_h(s,t)\longrightarrow K(s,t)~~\text{as }h\to0.$$
Fix $s<t$. If
$\int_s^t a(\tau)\,d\tau<\infty$,
the pointwise convergence of $c_h(\tau) A_h(\tau)$ to $c(\tau) a(\tau)$ and
the bound $A_h\leq C(1+a)$ allow us to apply the
dominated convergence theorem. Hence
$$\int_s^t c_h(\tau)A_h(\tau)\,d\tau\longrightarrow\int_s^t c(\tau)a(\tau)\,d\tau,$$
which gives $K_h(s,t)\to K(s,t)$.
If $\int_s^t a(\tau)\,d\tau=+\infty$,
Fatou's lemma yields
$$\liminf_{h\to0}\int_s^t c_h(\tau)A_h(\tau)\,d\tau
\geq\int_s^t c(\tau)a(\tau)\,d\tau=+\infty.$$
Consequently,
$$K_h(s,t)\longrightarrow0=K(s,t).$$
When $s=t$, we have $K_h(t,t)=K(t,t)=1$ by definition. Since we have already proved convergence for $s<t$, it follows that $K_h(s,t)\to K(s,t)$ as $h\to0$ for every $0\leq s\leq t\leq L$.

We now derive an integral representation for the
difference quotients. By the definitions of $A_h$
and $c_h$, they satisfy
\begin{equation*}
\begin{cases}
U_h'=A_h(t)(W_h-c_hU_h),\\
W_h'=-g_h(t)U_h.
\end{cases}
\end{equation*}
The second equation immediately gives
$$W_h(t)=W_h(0)-\int_0^t g_h(s)U_h(s)\,ds.$$
To obtain an integral formula for $U_h$, set
$R_h(t)=U_h(t)-\frac{W_h(t)}{c_h(t)}$.
Differentiating and using the equations above,
we obtain
$$R_h'=-c_h A_h R_h+\frac{g_h U_h}{c_h}+\frac{W_hc_h'}{c_h^2}.$$
If $A_h$ is integrable, the integrating factor
$K_h(s,t)$ gives the desired formula directly.
To cover the case where $A_h$ is not integrable,
we first truncate it. For $n\geq1$, put
$$A_{h,n}(t)=\min\{A_h(t),n\}.$$
Applying the integrating factor associated with
$c_h A_{h,n}$ to the equation for $R_h$, we obtain
\begin{equation}{\label{eq4.14aa}}
R_h(t)
=K_{h,n}(0,t)R_h(0)+\int_0^t K_{h,n}(s,t) \left(\frac{g_h(s)U_h(s)}{c_h(s)}+\frac{W_h(s)c_h'(s)}{c_h(s)^2}
+E_{h,n}(s)\right)ds,
\end{equation}
where
$$K_{h,n}(s,t)=\exp\left(-\int_s^t c_h(\tau)A_{h,n}(\tau)\,d\tau\right)$$
and
$$E_{h,n}(t)=
\begin{cases}
-c_h(t)(A_h(t)-A_{h,n}(t))R_h(t),
& A_h(t)<+\infty,\\
0,& A_h(t)=+\infty.
\end{cases}$$
For fixed $h$, we have $E_{h,n}(t)\to0$
pointwise as $n\to\infty$. Moreover,
$$|E_{h,n}(t)|\leq\frac{|\Phi(t,y_h(t))-\Phi(t,y_*(t))|}{h}.$$
The right-hand side is bounded on $[0,L]$ for each fixed $h$. Thus, dominated convergence applies. Since $A_{h,n}\longrightarrow A_h$, we also have
$$K_{h,n}(s,t)\longrightarrow K_h(s,t).$$
Passing to the limit in \eqref{eq4.14aa} gives
$$R_h(t)=K_h(0,t)R_h(0)+\int_0^t K_h(s,t)
\left(\frac{g_h(s)U_h(s)}{c_h(s)}+\frac{W_h(s)c_h'(s)}{c_h(s)^2}
\right)ds.$$
Recalling that $U_h=R_h+\frac{W_h}{c_h}$, we conclude that
\begin{align}{\label{eq4.13aabb}}
\begin{cases}
 W_h(t)&=W_h(0)-\int_0^t g_h(s)U_h(s)\,ds,\\
 U_h(t)&=\frac{W_h(t)}{c_h(t)}+K_h(0,t)R_h(0)
+\int_0^t K_h(s,t)
 \left(\frac{g_h(s)U_h(s)}{c_h(s)}
       +\frac{W_h(s)c_h'(s)}{c_h(s)^2}\right)ds .
\end{cases}
\end{align}

Choose a subsequence along which $\xi_h\to\xi$ as $h\to0$, and set $(U(0),W(0))=\xi$. Consider the integral system for $U$ and $W$ obtained from \eqref{eq4.13aabb} by replacing $c_h$, $g_h$, and $K_h$ with $c$, $g$, and $K$, respectively. The equation corresponding to the first line of \eqref{eq4.13aabb} is
\begin{equation}{\label{eq4.16}}
W(t)=W(0)-\int_0^t g(s)U(s)\,ds.
\end{equation}
In the equation corresponding to the second line of \eqref{eq4.13aabb}, the first term on the right-hand side is $\frac{W(t)}{c(t)}$. Substituting the above expression for $W(t)$ into this term and collecting the terms involving \(U(s)\) and $W(s)$ gives
\begin{equation}{\label{eq4.17}}
U(t)=\frac{W(0)}{c(t)}+K(0,t)\left(U(0)-\frac{W(0)}{c(0)}\right)
+\int_0^t\left[g(s)\left(\frac{K(s,t)}{c(s)}-\frac{1}{c(t)}\right)U(s)
+\frac{K(s,t)c'(s)}{c(s)^2}W(s)\right]\,ds.
\end{equation}
In equation \eqref{eq4.16} and \eqref{eq4.17}, the right-hand side is the sum of a term determined by the initial data $(U(0),W(0))$ and an integral over $[0,t]$. Each integrand is a linear combination of $U(s)$ and $W(s)$. The coefficients in these linear combinations are bounded and measurable for $0\le s\le t\le L$, since $K$ is measurable with $0\le K\le 1$, $c\ge m>0$, and both $g$ and $c'$ are bounded and measurable on $[0,L]$.

The successive substitution method gives a unique
bounded measurable solution. Indeed, if the kernels
are bounded by a constant $C$, the $j$-th iterated
integral is bounded by $\frac{(CL)^j}{j!}$
times the supremum norm of the inhomogeneous term.
Thus the resulting series converges uniformly.
Moreover, the limiting solution depends linearly
on the initial vector $\xi$.

We next compare the difference quotients
$(U_h,W_h)$ with the solution $(U,W)$ of the
limiting system. Set
$$d_h(t)=|U_h(t)-U(t)|+|W_h(t)-W(t)|.$$
Using the convergence of $c_h$, $g_h$ and $K_h$,
together with the integral identities, we obtain
$$d_h(t)\leq r_h(t)+C\int_0^t d_h(s)\,ds,$$
where $r_h$ is uniformly bounded and
$r_h(t)\to0$ for every fixed $t\in[0,L]$.
The latter convergence follows from the dominated
convergence theorem, since the kernels converge
pointwise and are uniformly bounded.

Since $r_h$ is uniformly bounded and converges
pointwise to zero, the dominated convergence
theorem gives
$\int_0^L r_h(t)\,dt\longrightarrow0$.
Integrating the preceding inequality and applying
Gronwall's inequality, we obtain
$\int_0^L d_h(t)\,dt\longrightarrow0$.
Consequently, the same inequality yields
$$d_h(t)\longrightarrow0~~\text{for every fixed }t\in[0,L].$$
Furthermore, the first integral identity and the
uniform convergence of $g_h$ imply that
$W_h\to W$ uniformly on $[0,L]$.

Finally, since the unit circle in $\mathbb R^2$
is compact, every sequence of unit initial
directions has a convergent subsequence. The
limiting solution depends linearly on $\xi$.
Therefore, the difference quotients converge
to a linear function of the initial direction,
which proves that the time-$t$ solution map is
Fr\'echet differentiable at
$(x_*(0),z_*(0))$.

\noindent\textbf{Step 3. Representation of the Derivative Matrix and Its Determinant Formula.}

For the truncated system \eqref{eq4.13bb}, let
$$\begin{pmatrix}
u_N(t)\\ w_N(t)
\end{pmatrix}
=S_N(t)
\begin{pmatrix}
u_0\\ w_0
\end{pmatrix},$$
where $(u_0,w_0)\in\mathbb R^2$ is arbitrary.
Set
$$R_N(t)=u_N(t)-\frac{w_N(t)}{c(t)}$$
and define
$$K_N(s,t)=\exp\left(-\int_s^t c(\tau)a_N(\tau)\,d\tau\right).$$
Integrating the second equation of \eqref{eq4.13bb}
and applying the integrating factor to the equation
for $R_N$, we obtain
$$w_N(t)=w_0-\int_0^t g(s)u_N(s)\,ds$$
and
$$u_N(t)=\frac{w_N(t)}{c(t)}+K_N(0,t)R_N(0)
+\int_0^t K_N(s,t)\left(\frac{g(s)u_N(s)}{c(s)}+\frac{w_N(s)c'(s)}{c(s)^2}
\right)ds.$$
Since $a_N(t)\longrightarrow a(t)$ as $N\to\infty$,
we have $K_N(s,t)\longrightarrow K(s,t)$.
Moreover, $0\leq K_N(s,t)\leq1$,
$c(t)\geq m>0$, and $g$ and $c'$ are bounded.
The two integral identities therefore give
$$|w_N(t)|\leq |w_0|+C\int_0^t|u_N(s)|\,ds,~~
|u_N(t)|\leq C(|u_0|+|w_0|)+C\int_0^t
\left(|u_N(s)|+|w_N(s)|\right)\,ds.$$
Combining these estimates and applying
Gronwall's inequality, we obtain
$$\sup_{t\in[0,L]}\left(|u_N(t)|+|w_N(t)|\right)\leq C_L(|u_0|+|w_0|),$$
where $C_L$ is independent of $N$.
Consequently, the matrices $S_N(t)$ are
uniformly bounded on $[0,L]$.

We next compare $(u_N,w_N)$ with the solution
$(U,W)$ of the limiting integral system obtained
in Step 2, with the same initial values
$(U(0),W(0))=(u_0,w_0)$. Set
$$d_N(t)=|u_N(t)-U(t)|+|w_N(t)-W(t)|.$$
Subtracting the two integral systems gives
\begin{equation}{\label{eq4.18}}
d_N(t)\leq r_N(t)+C\int_0^t d_N(s)\,ds,
\end{equation}
where $r_N$ contains the differences between
$K_N$ and $K$. Since $K_N(s,t)\to K(s,t)$
and $0\leq K_N(s,t)\leq1$, the dominated
convergence theorem gives
$$r_N(t)\longrightarrow0$$
for each fixed $t\in[0,L]$. Moreover, $r_N$
is uniformly bounded on $[0,L]$.

Applying the argument of Step 2 to \eqref{eq4.18}, we obtain
$\int_0^L d_N(s)\,ds\to0$ and $d_N(t)\to0$ for every $t\in[0,L]$.
The integral equation for $w_N$ then yields $w_N\to W$ uniformly on $[0,L]$.
Thus, for every initial vector $(u_0,w_0)$,
the solution of the truncated system converges
to the solution of the limiting integral system.
By Step 2, the latter gives the action of the
derivative of the time-$t$ solution map.
Therefore,
$$S_N(t)\longrightarrow D\mathcal P_t(x_*(0),z_*(0)),~~t\in[0,L].$$

It remains to calculate the determinant. The
coefficient matrix of \eqref{eq4.13bb} is
$$B_N(t)=
\begin{pmatrix}-c(t)a_N(t)&a_N(t)\\
-g(t)&0
\end{pmatrix}.$$
Since $\operatorname{tr}B_N(t)=-c(t)a_N(t)$,
Liouville's formula gives
$$\det S_N(T)=\exp\left(-\int_0^T c(t)a_N(t)\,dt\right).$$
Finally, since $a_N\longrightarrow a$ and $c\geq m>0$,
the monotone convergence theorem yields
$$\det S(T)=\lim_{N\to\infty}\det S_N(T)
=\exp\left(-\int_0^T c(t)a(t)\,dt\right).$$
Here we use the convention $\exp(-\infty)=0$.
This completes the proof.
\hfill$\square$

\section{A degenerate periodic equilibrium}
When both $\mu$ and $b$ are constant, if the large periodic solution $x_2(t;e)$ is constant then its momentum satisfies
$$y_*(t)=\phi_{p(t)}\left(x_2'(t;e)\right)=0~~\text{for every }t\in[0,T].$$
If, in addition, $p(t)<2$ for almost every $t\in[0,T]$, then $q(t)>2$ almost everywhere, and the coefficient $a(t)=0$ for almost every $t\in[0,T]$ defined in Lemma \ref{lem4.3aa}.
At such a solution the derivative of the
Poincar\'e map has a double multiplier $1$. We give a local stability criterion for
this case. Its proof uses a periodic Lyapunov function and requires only
continuity of the exponent in time.

\begin{Lemma}{\label{lem A.1}}
Let $q$ be continuous and $T$-periodic, with $q(t)\ge 2$ everywhere and
$q(t)>2$ for almost every $t$. Put $\Psi(t,y)=|y|^{q(t)-2}y$, with
$\Psi(t,0)=0$. Suppose that $g$ and $d$ are $C^1$ near $0$, that
$g(0)=0$, and that $k=g'(0)>0$ and $d_0=d(0)>0$. If $Tk<d_0$, the
origin of
\[
 u'=\Psi(t,y),\qquad y'=-g(u)-d(u)\Psi(t,y)
\]
is locally asymptotically stable.
\end{Lemma}

\begin{proof}
For a $T$-periodic function $v$, write
$\langle v\rangle=T^{-1}\int_0^T v(s)\,ds$.
Set $h(y)=\langle\Psi(\cdot,y)\rangle$ and $Q=\max_{[0,T]}q$.
For each fixed $y\ne0$, $\Psi(t,y)$ has the sign of $y$. Differentiation
under the integral gives
\[
 \frac{|h(y)|}{|y|}
 \le h'(y)=\big\langle(q(\cdot)-1)|y|^{q(\cdot)-2}\big\rangle
 \le (Q-1)\frac{|h(y)|}{|y|}.
\]
Since $q>2$ almost everywhere, dominated convergence gives
$h'(y)\to0$ as $y\to0$. Also $h(0)=h'(0)=0$.
All estimates below involving $t$ are uniform over a period.

Choose $\eta>0$ so that $(1+\eta)Tk<d_0$. Define
\[
 J(t,y)=\eta T h(y)+
 \frac{1}{T}\int_t^{t+T}(t+T-s)\Psi(s,y)\,ds .
\]
The endpoint differentiation formula gives $J_t=h-\Psi$ and uses only
continuity in $t$. The positivity of the integration weight yields
\[
 |J(t,y)|\le (1+\eta)T|h(y)|,\qquad
 \eta T h'(y)\le J_y(t,y)\le(1+\eta)T h'(y).
\]
A second periodic correction will cancel a mixed term from the damping.
Set
$$D(y)=\langle\Psi(\cdot,y)J_y(\cdot,y)\rangle,~~
 H(y)=\int_0^y\big(h(v)-d_0 D(v)\big)\,dv,~~
 B(t,y)=d_0\int_0^t\big(\Psi(s,y)J_y(s,y)-D(y)\big)\,ds.$$
In particular $B(t+T,y)=B(t,y)$. Because
$\langle|\Psi(\cdot,y)|\rangle=|h(y)|$, there is a constant $C$ such
that
\[
 |D(y)|+\sup_t|B(t,y)|\le C|h(y)|h'(y).
\]
We also have $\sup_t|B_y(t,y)|\le C h'(y)^2$ after increasing $C$.
Indeed, for $y\ne0$,
$|\Psi_{yy}|\le (Q-2)\Psi_y/|y|$, so that
$|J_{yy}|\le(1+\eta)T(Q-2)h'(y)/|y|$. Consequently,
\[
 \big\langle|\partial_y(\Psi J_y)|\big\rangle
 \le (1+\eta)T h'(y)^2+
 (1+\eta)T(Q-2)\frac{|h(y)|}{|y|}h'(y)
 \le C h'(y)^2 .
\]
Differentiating the definition of $B$ and integrating this bound over a
period gives the asserted estimate. In particular
$B=o(|h|)$, $B_y=o(h')$ and $H'/h\to1$ as $y\to0$, $y\ne0$.
The bounds on $J,B$ and their derivatives show that $J_y$ and $B_y$
extend continuously to $y=0$ with value zero. Their time derivatives
also extend continuously there by the defining equations.

Consider the $T$-periodic function
\[
 V(t,u,y)=\int_0^u g(v)\,dv+H(y)+g(u)\big(J(t,y)+B(t,y)\big).
\]
The first term is $ku^2/2+o(u^2)$. Put
$H_0(y)=\int_0^y h(v)\,dv=\langle |y|^{q(\cdot)}/q(\cdot)\rangle$.
Then $H/H_0\to1$ as $y\to0$, and
\[
 \frac{|h(y)|^2}{H_0(y)}
 \le Q\frac{|h(y)|}{|y|}\longrightarrow0 .
\]
It follows that $g(u)(J+B)=o(u^2+H_0(y))$ uniformly in $t$.
Thus $V$ is uniformly positive definite in a neighborhood of the origin.

Along a trajectory, using $J_t=h-\Psi$, $B_t=d_0(\Psi J_y-D)$
and $H'=h-d_0D$, we obtain
$$ \dot V=-\left[d(u)H'(y)-g'(u)(J+B)\right]\Psi(t,y)
             -(J_y+B_y)g(u)^2+\big[(d_0-d(u))J_y-d(u)B_y\big]g(u)\Psi(t,y).$$
The strict inequality $(1+\eta)Tk<d_0$ and the bounds on $J,B,H'$
make the first term at most $-c_1h\Psi$ in a sufficiently small
neighborhood, for some $c_1>0$. Indeed,
$\liminf_{(u,y)\to(0,0),\,y\ne0}
 [d(u)H'-g'(u)(J+B)]/h\ge d_0-(1+\eta)Tk$ uniformly in $t$.
Likewise $J_y+B_y\ge c_2h'$ for some $c_2>0$.
The coefficient of $g(u)\Psi$ in the second line is $o(h')$
as $(u,y)\to(0,0)$. For $0<|y|\le1$, one has
$|\Psi(t,y)|\le|y|$ and hence
$h'(y)\Psi(t,y)^2\le(Q-1)h(y)\Psi(t,y)$.
Applying Young's inequality to the last term and shrinking the
neighborhood therefore gives
\[
 \dot V\le-\frac{c_1}{2}h(y)\Psi(t,y)
           -\frac{c_2}{2}h'(y)g(u)^2\le0 .
\]
This proves local stability. For attraction, adjoin the phase
$t\bmod T$ and restrict the resulting system to a sufficiently small
compact sublevel neighborhood of the zero solution. Its flow is
well defined since $\Psi(t,\cdot)$ is uniformly locally Lipschitz for
$q\ge2$. The displayed estimate is strict at every point with
$y\ne0$. On $y=0$ the momentum equation gives $y'=-g(u)$, and
$g'(0)>0$ makes $0$ the only nearby zero of $g$.
Thus the largest invariant subset of $\{\dot V=0\}$ in this neighborhood
is the phase circle $u=y=0$. The invariance principle yields local
asymptotic stability.
\end{proof}

\end{document}